\documentclass[preprint,12pt,nonatbib]{elsarticle}
\usepackage[T1]{fontenc}
\usepackage{lmodern}
\usepackage[utf8]{inputenc}
\usepackage{amsmath,amssymb,amsthm,bm}
\numberwithin{equation}{section}
\usepackage{booktabs,enumitem,float,caption,indentfirst,multirow}
\usepackage{placeins}
\usepackage{graphicx}
\usepackage[unicode,hidelinks]{hyperref}
\hypersetup{pdftitle={An operator iteration method based on neural networks for solving nonsymmetric partial differential equations to machine precision},pdfauthor={Yi Sun, Zhaodong Xu, Zhiqiang Sheng}}

\newtheorem{lemma}{Lemma}[section]
\newtheorem{theorem}[lemma]{Theorem}
\newcommand{\R}{\mathbb R}
\newcommand{\N}{\mathbb N}
\newcommand{\Om}{\Omega}
\newcommand{\norm}[1]{\left\|#1\right\|}
\newcommand{\dd}{\,\mathrm d}
\newcommand{\Einf}{E_\infty}

\allowdisplaybreaks
\makeatletter
\def\ps@pprintTitle{\let\@oddhead\@empty
  \let\@evenhead\@empty
  \let\@oddfoot\@empty
  \let\@evenfoot\@oddfoot
}
\makeatother

\begin{document}

\begin{frontmatter}

\title{An operator iteration method
based on neural networks for solving
nonsymmetric partial differential equations to machine precision}

\author[iapcm]{Yi Sun}
\ead{sunyi_math@163.com}
\author[iapcm]{Zhaodong Xu}
\ead{xuzhaodong_math@163.com}
\author[iapcm,pku]{Zhiqiang Sheng\corref{cor1}}
\ead{sheng_zhiqiang@iapcm.ac.cn}
\cortext[cor1]{Corresponding author.}

\affiliation[iapcm]{
  organization={National Key Laboratory of Computational Physics, Institute of Applied Physics and Computational Mathematics},
  city={Beijing}, postcode={100088}, country={China}}

\affiliation[pku]{
  organization={HEDPS, Center for Applied Physics and Technology, and College of Engineering, Peking University},
  city={Beijing}, postcode={100871}, country={China}}

\begin{abstract}
\small
We propose an operator iteration method (OI-GMRES) that combines neural networks with the generalized minimal residual method (GMRES) for solving partial differential equations (PDEs) with nonsymmetric operators. Starting from an initial function satisfying the boundary conditions, we progressively expand the approximation subspace by solving auxiliary equations to obtain new basis functions. Solving an auxiliary equation is analogous to introducing a preconditioning technique. Modified Gram-Schmidt orthogonalization reduces the residual minimization problem for the PDE to a residual minimization problem for a small-scale algebraic system. We derive error estimates for the boundary correction, establish the equivalence between the PDE residual and the residual of the small-scale algebraic system, and prove that the PDE residual is nonincreasing with the iteration count. We extend our method to a class of nonlinear PDEs by employing linearization strategies such as Picard and Newton linearization. Numerical experiments cover four linear and six nonlinear examples, including the incompressible and compressible Navier-Stokes equations and the Euler equations. The numerical results show that OI-GMRES can attain solution accuracy at the level of machine precision.
\end{abstract}

\begin{keyword}
\small
Nonsymmetric partial differential equations \sep Operator iteration \sep Neural networks\sep Generalized minimal residual method \sep Residual minimization
\end{keyword}

\end{frontmatter}

\section{Introduction}

In recent years, methods based on neural networks for solving partial differential equations have developed rapidly.
Physics-informed neural networks (PINNs)
determine the network parameters by minimizing the corresponding residual loss \cite{pinn,pinnloss,gradientpath}.
Because training neural-network parameters entails nonconvex optimization, the accuracy is unsatisfactory \cite{pinnloss,snn}. Achieving high accuracy with neural network-based methods therefore
remains an intrinsic challenge.

In fluid mechanics, Raissi et al.~\cite{hiddenfluid} used PINNs to infer velocity and pressure from flow visualizations. To solve the Navier--Stokes equations, Jin et al.~\cite{nsfnets} developed NSFnets for incompressible flows, while Song et al.~\cite{songfenn} used a feature-enhanced neural network for compressible flows. Wassing et al.~\cite{eulerpinn} solved the steady two-dimensional Euler equations by adaptively reducing artificial viscosity during PINN training. These equations involve several coupled flow variables. Obtaining highly accurate approximate solutions for such nonlinear systems remains a challenge for neural network-based methods.

To improve accuracy, one class of methods separates the construction of network features from the determination of combination coefficients; for linear equations, the output coefficients can be determined by linear least squares once the features are fixed. The physics-informed extreme learning machine (PIELM) proposed by Dwivedi and Srinivasan uses fixed random hidden-layer parameters and determines the output-layer coefficients from the equation and boundary conditions\cite{pielm}. Dong and Li combined extreme learning machines with domain decomposition, using local networks to represent the approximate solution on each subdomain\cite{elm}. The subspace method based on neural networks (SNN) proposed by Xu and Sheng uses equation information to train basis functions and seeks an approximate solution in the trained subspace\cite{snn}. Building on this approach, Liu, Xu, and Sheng extended SNN to the weak form and used the Galerkin method to determine the approximate solution\cite{snnweak}; Fu and Sheng, with their coauthors, combined domain decomposition with SNN, further improving the solution accuracy\cite{ddsnn}; Wu and Sheng improved computational accuracy for multiscale and high-frequency problems by combining frequency adaptation with subspace solution\cite{masnn}. These studies show that neural networks can be used to construct approximation spaces, after which corresponding numerical methods determine approximate solutions. However, seeking an approximate solution in a given space cannot eliminate the approximation error of the space itself. If the subspace cannot approximate the solution space sufficiently well, improving only the solution accuracy of the linear system still makes it difficult to obtain a highly accurate solution. Therefore, it is worth investigating how to further adjust or expand the neural network subspace based on the solution results.

Another class of methods improves accuracy through successive corrections. Aldirany et al. trained subsequent networks for the residual equation of the current approximation, forming a multilevel solution procedure\cite{multilevel}; Wang and Lai used multistage networks, retraining for the current problem at each stage to approximate the error left by previous stages and adjusting its scale, and obtained results at the level of machine precision in some tests\cite{multistage}. Such methods can focus subsequent training on the error that has not yet been eliminated, but the actual effect of a correction still depends on the approximation quality of the new network and on how the corrections are combined. HINTS, proposed by Zhang et al., alternates between a neural operator and relaxation steps, using their effects on different error components to improve the solution procedure\cite{hints2024}.

The successive correction and hybrid iterative methods described above both involve continuous updates of the approximate solution. Thus, in addition to the accuracy of a single solve, it is necessary to examine whether the update process itself can continue to improve the approximation. In this process, network training errors, ill-conditioning of linear systems, and approximation errors in the corrections at each step may all affect the final accuracy. Related error analyses provide a basis for understanding this issue. Mishra and Molinaro used equation stability to relate the solution error of PINNs to the training error and the number of sampling points\cite{pinnerror}. Such error estimates describe the relationship between the residual and the solution error, but do not imply that training a new network guarantees a decrease in the solution error. Ainsworth and Dong formed Galerkin approximations by progressively constructing network function spaces, used error indicators to control the iteration, and provided a corresponding convergence analysis\cite{galerkinneural}.

Xu and Sheng, with their coauthors, proposed an operator iteration method based on neural networks (OI-SD) for symmetric elliptic equations, combining neural networks with the steepest descent method and formulating the iteration directly at the continuous-operator level \cite{oisd}.
The method uses a neural network-based method to generate a search direction, and then obtain the step size by minimizing the energy functional along this direction. Numerical experiments show that its errors can reach the level of machine precision.
However, this method does not work for nonsymmetric PDE.

For nonsymmetric problems, residual minimization provides a way to construct updates without relying on a symmetric energy structure. The generalized minimal residual method (GMRES) provides a residual minimization method for nonsymmetric linear systems\cite{saadbook,gmres}. It constructs a space by Arnoldi orthogonalization and converts residual minimization in the current space into a small-scale least-squares problem; whenever a direction is added, the combination coefficients of all directions are recomputed. Flexible GMRES further allows different preconditioners at different steps\cite{flexible}.

In this paper, we combine neural network methods with the GMRES method for solving linear algebraic systems and propose an operator iteration method based on neural networks (OI-GMRES) for solving nonsymmetric partial differential equations.
We seek an approximate solution by minimizing the equation residual norm over a progressively expanded approximation subspace.
Starting from an initial function satisfying the boundary conditions, we use a neural network to solve an auxiliary equation at each step. Boundary correction yields a new basis function satisfying the homogeneous boundary conditions. Modified Gram--Schmidt orthogonalization then gives a relation between the images of the basis functions under the weighted differential operator and a set of orthogonal functions. The coefficients in this relation form an upper Hessenberg matrix.
We express the approximate solution as the initial function plus a linear combination of the basis functions. Using the upper Hessenberg matrix, we reduce residual minimization to a small-scale least-squares problem. Whenever we add a basis function, we solve this problem to update all the combination coefficients.
The solution accuracy of each auxiliary equation affects how well the resulting approximation subspace represents the required correction.
Solving an auxiliary equation is analogous to introducing a preconditioning technique.
For nonlinear PDEs, we apply the same procedure to the linear correction equations obtained by Picard and Newton linearizations.

The main work of this paper is as follows:
\begin{enumerate}
\item We propose OI-GMRES, an operator iteration method based on neural networks for solving nonsymmetric partial differential equations. The method expands the approximation subspace by generating basis functions from auxiliary equations and uses modified Gram--Schmidt orthogonalization to reduce residual minimization to a small-scale least-squares problem.

\item We derive error estimates for boundary correction, establish the equivalence between the residual of the partial differential equation and the
residual of the small-scale algebraic system, and prove that the residual of the partial differential equation does not increase as the number of
iterations increases.

\item We examine the performance of OI-GMRES on four linear and six nonlinear examples, covering both scalar PDEs and coupled nonlinear systems. The latter include the incompressible and compressible Navier--Stokes equations and the Euler equations.
    The numerical results show that OI-GMRES can attain solution accuracy at the level of machine precision.
\end{enumerate}

The remainder of this paper is organized as follows: Section~\ref{sec:method} introduces the construction of the method; Section~\ref{sec:analysis} presents the theoretical analysis; Section~\ref{sec:experiments} reports the numerical experiments; and Section~\ref{sec:conclusion} concludes the paper.

\section{Methodology}\label{sec:method}
\subsection{Problem description}

Consider the Dirichlet problem:
\begin{equation}
\begin{cases}\mathcal L u( x)=f(x),& x\in\Om,\\u( x)=g( x),& x\in\partial\Om.
\end{cases}
\end{equation}
Here, $\Om=(0,1)^d$ is the domain, $d\in\N$ is the spatial dimension, $ x=(x_1,\ldots,x_d)^T$, $\mathcal L$ is a given differential operator, $f$ is the source term, and $g$ is the boundary condition. The operator may be linear or nonlinear. We first consider the linear case.

For nonhomogeneous boundary conditions, construct an initial function $u_0$ from the given function $g$. Setting $v=u-u_0$ transforms the problem into
\begin{equation}
\begin{cases}\mathcal L v( x)=f( x)-\mathcal L u_0( x),& x \in\Om,\\v( x)=0,&x\in\partial\Om.
\end{cases}
\end{equation}
The function $u_0$ needs to satisfy the boundary conditions. For time-dependent problems, $u_0$ satisfies both the initial and boundary conditions.

The function inner product and norm used in this paper are defined as
\begin{equation}\langle v,w\rangle=\int_\Omega v(x)w(x)\dd x,\qquad
\norm{v}_{L^2(\Omega)}=\langle v,v\rangle^{1/2},\end{equation}
where $v$ and $w$ are square-integrable functions.

\subsection{Operator iteration method based on neural networks}

\begin{figure}[H]
\centering
\includegraphics[width=\linewidth]{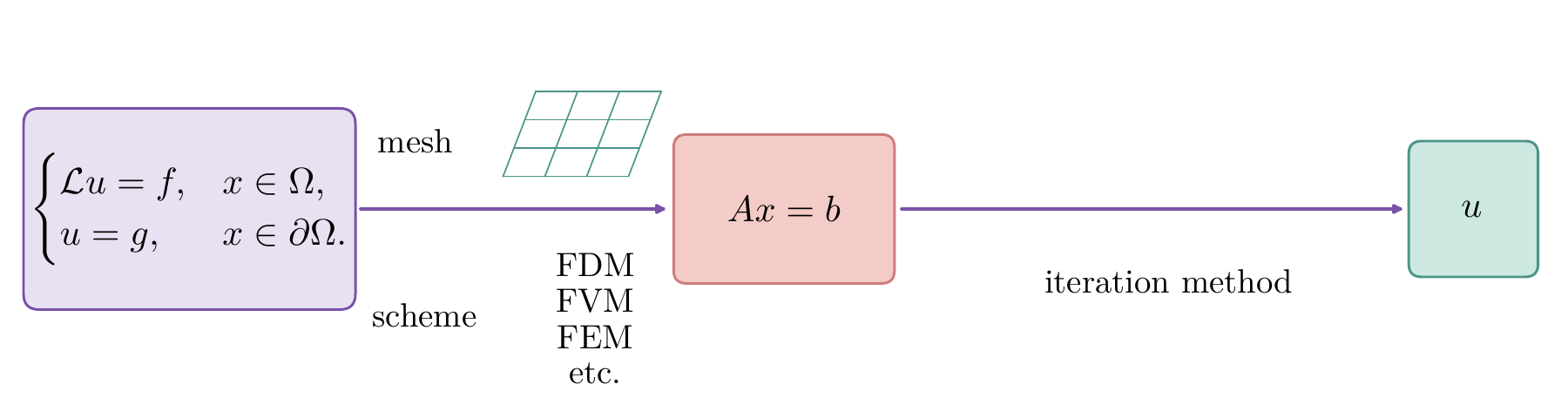}
\caption{Solution approaches for traditional numerical methods.}\label{fig:discrete_vs_neural}
\end{figure}

We first briefly review how traditional methods solve the above equation. The computational domain is meshed. A suitable discretization scheme, such as a finite difference, finite volume, or finite element method, is then selected to discretize the equation. A linear algebraic system is formed, and finally an iterative method is used to solve the linear algebraic system and obtain the numerical solution. The solution procedure is shown in Figure~\ref{fig:discrete_vs_neural}.

\begin{figure}[H]
\centering
\includegraphics[width=\linewidth]{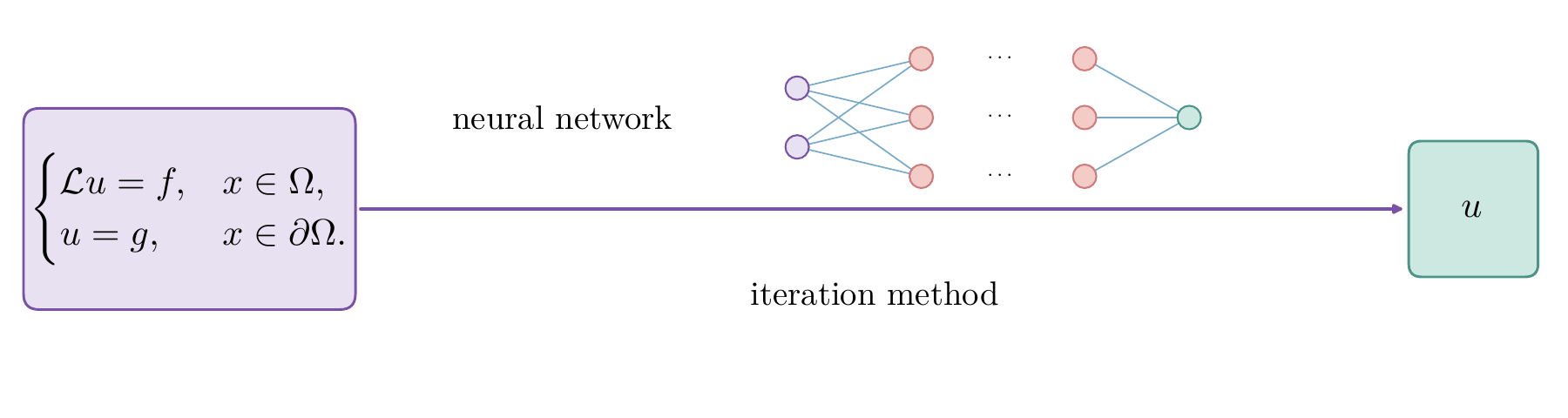}
\caption{Solution approaches for operator iteration methods based on neural networks.}\label{fig:neural_iteration}
\end{figure}

With the rapid development of machine learning methods, can we bypass meshing and discretization schemes without forming the linear algebraic system corresponding to the partial differential equation? The answer is yes. This paper proposes an operator iteration method based on neural networks for solving general partial differential equations, applying an iterative method directly to the partial differential equation.
Inspired by iterative methods for linear algebraic systems, we use neural networks to generate basis functions and progressively improve the solution accuracy through iteration. The solution procedure is shown in Figure~\ref{fig:neural_iteration}.

\begin{figure}[H]
\centering
\includegraphics[width=\linewidth]{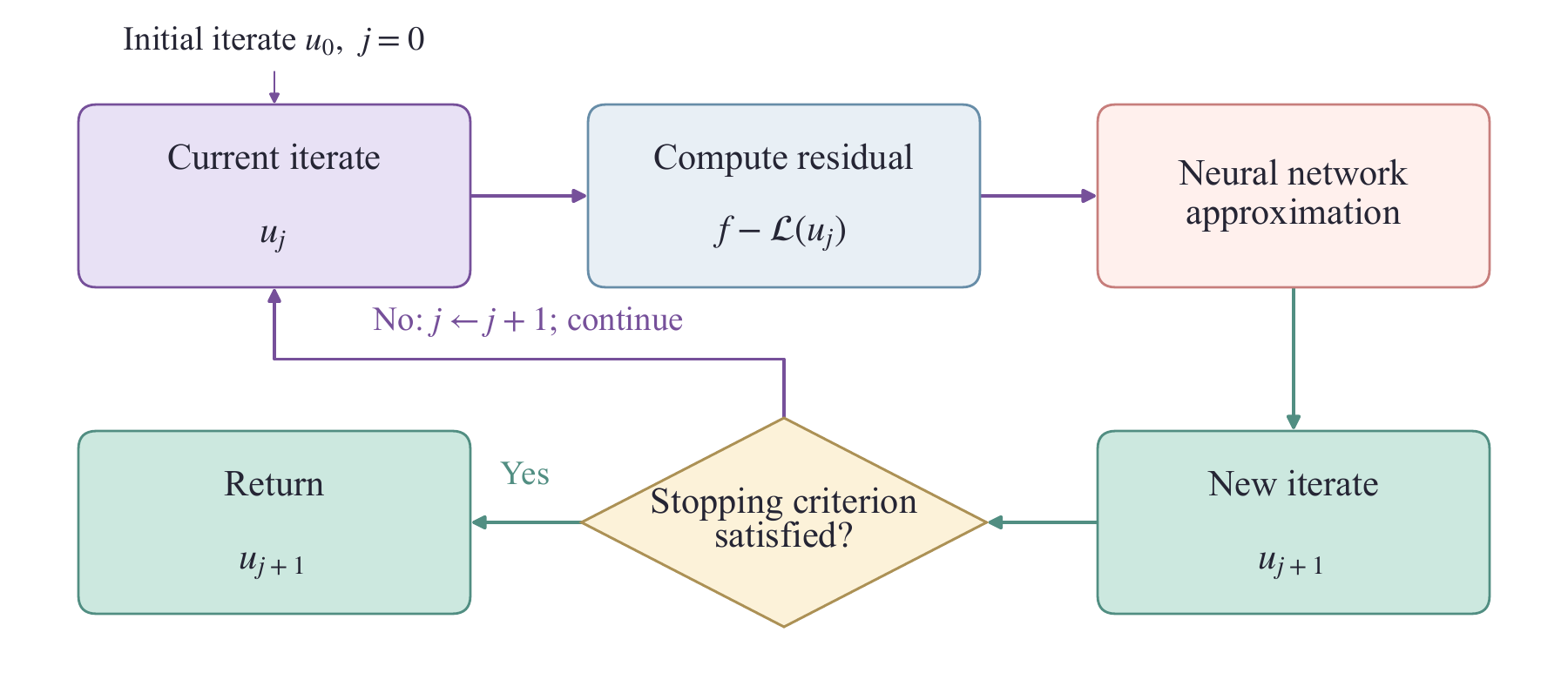}
\caption{Iterative solution procedure for the operator iteration method based on neural networks.}\label{fig:nn_iteration_process}
\end{figure}

Suppose that the current iterate $u_j$ is known.
During the iteration, neural networks are used to obtain new basis functions and progressively expand the approximation subspace. The next iterate $u_{j+1}$ is then obtained from the existing basis functions. This iterative procedure is shown in Figure~\ref{fig:nn_iteration_process}.

For nonsymmetric linear systems, the generalized minimal residual method (GMRES) iterates by minimizing the residual norm in a progressively expanded subspace~\cite{gmres}. Below, we describe the method applied to functions, assuming that each function below has the required derivatives and is zero on the boundary. The corresponding iterative procedure is as follows:
\begin{enumerate}
\item Initialize the iteration. Select a function $u_0$ satisfying the boundary conditions and compute $r_0=f-\mathcal Lu_0$. If $\norm{r_0}_{L^2(\Omega)}=0$, terminate the iteration; otherwise, set $q_1=r_0/\norm{r_0}_{L^2(\Omega)}$ and begin the iteration.
\item Generate orthogonal functions. At step $j$, set $r=\mathcal Lq_j$ and, for $i=1,\ldots,j$, compute successively
\begin{equation}
\begin{aligned}
h_{ij}&=\langle q_i,r\rangle,\\
r&\gets r-h_{ij}q_i.
\end{aligned}
\end{equation}
Set $h_{j+1,j}=\|r\|_{L^2(\Omega)}$. If $h_{j+1,j}\ne 0$, define the next orthogonal function as $q_{j+1}=r/h_{j+1,j}$. Thus, each $\mathcal Lq_j$ is a linear combination of the existing orthogonal functions and the new orthogonal function.
\item Construct the upper Hessenberg matrix. Add the above coefficients as a new column to $H_j=(h_{ik})\in\R^{(j+1)\times j}$, where the entries in column $k$ below row $k+1$ are all zero. The following relation then holds:
\begin{equation}[\mathcal L q_1,\ldots,\mathcal L q_j]=[q_1,\ldots,q_{j+1}]H_j.\end{equation}
\item Obtain a new iterative solution. Using orthogonality and the matrix relation, convert the residual minimization problem into the following equivalent problem:
\begin{equation}y^{(j)}=\arg\min_{y\in\R^j}\norm{\norm{r_0}_{L^2(\Omega)} e_1-H_jy}_2,\end{equation}
where $e_1=(1,0,\ldots,0)^T\in\R^{j+1}$. The resulting iterative solution is
\begin{equation}u_j=u_0+\sum_{k=1}^j y_k^{(j)}q_k.\end{equation}
All coefficients are recomputed whenever an orthogonal function is added.
\item Check convergence. Determine whether the stopping criterion is satisfied. If it is, return $u_j$; otherwise, continue the iteration.
\end{enumerate}

In the above iteration, generating the next function directly from $\mathcal L q_j$ would cause two difficulties. First, direct recursion requires boundary compatibility. Since the existing orthogonal functions $q_i$ are zero on the boundary, subtracting a combination of these functions from $\mathcal Lq_j$ cannot eliminate the nonzero boundary trace of $\mathcal Lq_j$. However, for the next orthogonal function to remain zero on the boundary, both $q_j$ and $\mathcal L q_j$ need to be zero there. General differential operators, however, do not automatically preserve these conditions. Second, repeatedly applying the differential operator $\mathcal L$ requires derivatives of increasingly high order of the initial residual function. When functions are represented by neural networks, increasing the derivative order significantly increases the computational cost of automatic differentiation and may even cause exploding derivatives.

\subsection{Boundary treatment}\label{sec:boundary}

To address the first difficulty, namely, satisfying boundary compatibility, we first define a restricting function on the normalized domain:
\begin{equation}\varphi(x)=\prod_{k=1}^d x_k(1-x_k).\end{equation}
It is $x_1(1-x_1)$ in one dimension and $x_1(1-x_1)x_2(1-x_2)$ in two dimensions. The treatment of the time dimension in time-dependent problems will be introduced in the numerical experiments section.

To make a function satisfy the homogeneous boundary conditions exactly, we also need to define a boundary correction operator $\psi$.
From the values of the function on the boundary, construct an auxiliary function with the same boundary values,
and then subtract this auxiliary function from the original function so that the corrected function is exactly zero on the boundary. Specifically, for a function $v$, let $B_v$ be the auxiliary function constructed from the boundary values of $v$, satisfying
\begin{equation}
B_v|_{\partial\Omega}=v|_{\partial\Omega}.
\end{equation}
Define the boundary correction operator
\begin{equation}
\psi[v]=v-B_v.
\end{equation}
It follows that
\begin{equation}
\psi[v]|_{\partial\Omega}
=v|_{\partial\Omega}-B_v|_{\partial\Omega}=0.
\end{equation}

For example, on the one-dimensional interval $(0,1)$,
linear interpolation at the endpoints can be used as the auxiliary function:
\begin{equation}\label{eq:shift1d}
\psi[v(x_1)]=v(x_1)-(1-x_1)v(0)-x_1 v(1).
\end{equation}
On a two-dimensional rectangular domain,
interpolation along the four edges can be used, with the values at the four corners subtracted to account for double counting:
\begin{equation}\label{eq:shift2d}
\begin{aligned}
\psi[v(x_1,x_2)]={}&v(x_1,x_2)
 -(1-x_1)v(0,x_2)-x_1v(1,x_2)\\
&-(1-x_2)v(x_1,0)-x_2v(x_1,1)\\
&+(1-x_1)(1-x_2)v(0,0)+x_1(1-x_2)v(1,0)\\
&+(1-x_1)x_2v(0,1)+x_1x_2v(1,1).
\end{aligned}
\end{equation}
This function is exactly zero on the boundary.

\subsection{Preconditioning}
To address the second difficulty, namely, avoiding repeated higher-order differentiation, we introduce an auxiliary equation and use a neural network method to solve it. Solving an auxiliary equation is analogous to introducing a preconditioning technique.

Suppose that the iteration has reached step $j$ and $q_j$ is known. Use a neural network method to solve the following auxiliary equation for $p$:
\begin{equation}\label{eq:auxi}
\begin{cases}\mathcal L p=q_j,&x\in\Om, \\p=0,&x\in\partial\Om.\end{cases}
\end{equation}
Denote the resulting approximate solution by $\hat p_j$. In general, the auxiliary equation can only be solved approximately, and $\mathcal L \hat p_j$ is usually not exactly equal to $ q_j$. This acts as a form of preconditioning. The solution accuracy of this equation does not directly determine the final solution accuracy, but affects the convergence rate of the iteration. For example, in exact arithmetic, if the first auxiliary equation is solved exactly, a single outer iteration suffices to reduce the residual of the original equation to zero.

The auxiliary equation can be solved using different neural network methods. In this paper, we use SNN~\cite{snn} to solve the auxiliary equation. Specifically, for the $j$th auxiliary equation, consider a single-hidden-layer network with hidden-layer width $M$ and hidden-layer parameters $\theta=(W,b)$, where $W$ is the weight matrix and $b$ is the bias vector. The output of the $\ell$th neuron is
\begin{equation}
\rho_\ell(x;\theta)=\sin(w_\ell^{T}x+b_\ell),\qquad \ell=1,\ldots,M.
\end{equation}
Let $c=(c_1,\ldots,c_M)^T$ denote the output-layer coefficients. The network and the subspace spanned by its neuron outputs are, respectively,
\begin{equation}
N(x;\theta,c)=\sum_{\ell=1}^{M}c_\ell\rho_\ell(x;\theta),\qquad
\mathcal V(\theta)=\operatorname{span}\{\rho_\ell(x;\theta):1\leq\ell\leq M\}.
\end{equation}
We train $\theta$ and $c$ jointly with Adam to minimize the squared $L^2(\Omega)$ norm of the residual of the auxiliary equation. We retain the optimal hidden-layer parameters $\theta_j^*$ corresponding to the smallest loss attained during training.
With $\theta_j^*$ fixed, we recompute $c$ by solving the least-squares problem formed from the auxiliary equation and the homogeneous boundary conditions at the collocation points. We precondition this problem as in~\cite{equilibration} and denote the resulting coefficient matrix and right-hand side by $A_j$ and $b_j$, respectively.
The optimal output-layer coefficients $c_j^*$ minimize $\norm{A_jc-b_j}_2$. As in Algorithm~1(c), we set $\theta_j=\theta_j^*$.
The approximate solution of the $j$th auxiliary equation can then be expressed as
\begin{equation}
\hat p_j(x;\theta_j)=N(x;\theta_j^*,c_j^*)=\sum_{\ell=1}^{M}c_{j,\ell}^*\rho_\ell(x;\theta_j^*).
\end{equation}
Different auxiliary equations may use different widths and parameters. After each auxiliary equation is solved, its neural network parameters remain fixed, and the iteration proceeds according to the method in the next subsection.

\subsection{Operator iteration}\label{sec:iteration}
We now describe the specific algorithm.
Let $\Theta_0=\varnothing$ and $\Theta_j=\{\theta_1,\ldots,\theta_j\}$ ($j\geq1$). The neural network parameters are written explicitly below: the $j$th basis function depends on $\theta_j$; $q_i$ and $\bar q_i$ are constructed from the first $i-1$ basis functions and depend on $\Theta_{i-1}$; the orthogonal remainder, function columns, and iterative solution at step $j$ depend on $\Theta_j$. The initial function, initial residual, and restricting function are independent of the network parameters. To simplify the notation, the dependence of the inner product coefficients and least-squares coefficients on the generated parameters is not indicated separately.

Given an initial function $u_0$ satisfying the boundary conditions, compute
\begin{equation*}r_0(x)=f-\mathcal L u_0,\qquad \bar r_0(x)=\varphi(x) r_0(x),\qquad
\beta=\left(\int_\Om {\bar r}_0^2 (x) \dd x\right)^{1/2}.\end{equation*}
If $\beta=0$, terminate the algorithm; otherwise, set $q_1(x;\Theta_0)=r_0(x)/\beta$ and proceed with the iteration.

Suppose that at most $m$ steps are performed and the iteration has reached step $j$ $(j\ge 1)$. Set
\begin{equation*} \bar q_j(x;\Theta_{j-1})=\varphi(x) q_j(x;\Theta_{j-1}).\end{equation*}
We solve the auxiliary equation~\eqref{eq:auxi} to obtain $\hat p_j(x;\theta_j)$.
Since the equation is solved only approximately, $\hat p_j(x;\theta_j)$ generally does not satisfy the boundary conditions exactly. To ensure that the resulting function satisfies the homogeneous boundary conditions, apply a boundary correction operator $\psi$ and set
\begin{equation}p_j(x;\theta_j)=\psi [\hat p_j(x;\theta_j)].\end{equation}
The resulting function $p_j(x;\theta_j)$ is called a basis function. At this point, $p_j(x;\theta_j)$ satisfies the homogeneous boundary conditions, but $\mathcal L p_j(x;\theta_j)$ is not necessarily zero on the boundary.
After obtaining the basis function $p_j(x;\theta_j)$, compute
\begin{equation}r(x;\Theta_j)=\mathcal L p_j(x;\theta_j)\end{equation}
and set
\begin{equation}\bar r(x;\Theta_j)=\varphi (x) r(x;\Theta_j).\end{equation}

Next, perform modified Gram--Schmidt orthogonalization on $\bar r(x;\Theta_j)$. For $i=1,\ldots,j$, compute
\begin{equation}\label{eq:mgs}
\begin{aligned}
h_{ij}&= \langle \bar q_i(\cdot;\Theta_{i-1}),\bar r(\cdot;\Theta_j)\rangle,\\
\bar r(x;\Theta_j)&\gets\bar r(x;\Theta_j)-h_{ij}\bar q_i(x;\Theta_{i-1}),\\
r(x;\Theta_j)&\gets r(x;\Theta_j)-h_{ij}q_i(x;\Theta_{i-1}).
\end{aligned}
\end{equation}
Set $h_{j+1,j}= \left(\int_\Om (\bar r(x;\Theta_j))^2 \dd x\right)^{1/2}$. If $h_{j+1,j}=0$, complete the least-squares update in~\eqref{eq:outerls}--\eqref{eq:uj} and return $u_j$. Otherwise, continue the iteration by setting $\bar q_{j+1}(x;\Theta_{j})=\bar r(x;\Theta_j)/h_{j+1,j}$, with $q_{j+1}(x;\Theta_{j})=r(x;\Theta_j)/h_{j+1,j}$ as well.

Denote the basis functions and orthogonal functions generated in the first $j$ steps, respectively, by
\begin{equation*}
\begin{aligned}
P_j(x;\Theta_j)&=[p_1(x;\theta_1),\ldots,p_j(x;\theta_j)],\\
\bar Q_{j+1}(x;\Theta_j)&=[\bar q_1(x;\Theta_0),\ldots,\bar q_{j+1}(x;\Theta_{j})].
\end{aligned}
\end{equation*}
Let $\bar{\mathcal L}=\varphi \mathcal L$.
Applying $\bar { \mathcal L}$ to $P_j(x;\Theta_j)$ gives
\begin{equation}
\bar { \mathcal L} P_j(x;\Theta_j)
=[\bar { \mathcal L} p_1(x;\theta_1),\ldots,\bar{ \mathcal L} p_j(x;\theta_j)].
\end{equation}
Let $H_j=(h_{ik})_{\substack{1\leq i\leq j+1\\1\leq k\leq j}}\in\R^{(j+1)\times j}$ be the upper Hessenberg matrix generated by the above recursion.
Then the following relation holds:
\begin{equation}\bar { \mathcal L} P_j(x;\Theta_j)=\bar Q_{j+1}(x;\Theta_j)H_j.\end{equation}
A detailed proof will be given in the next section.

Using orthogonality, the residual minimization problem can be converted into minimizing $\norm{\beta e_1-H_jy}_2$, namely,
\begin{equation}\label{eq:outerls}
y^{(j)}=\arg\min_{y\in\R^j}\norm{\beta e_1-H_jy}_2,
\end{equation}
where $e_1\in\R^{j+1}$ is the unit vector whose first component is 1.
Thus, the iterative solution can be expressed as
\begin{equation}\label{eq:uj}
u_j(x;\Theta_j)=u_0(x)+P_j(x;\Theta_j)y^{(j)}
=u_0(x)+\sum_{k=1}^j y_k^{(j)}p_k(x;\theta_k).
\end{equation}
It is worth noting that all coefficients $y^{(j)}$ must be recomputed whenever a new basis function $p_j(x;\theta_j)$ is obtained, while the existing basis functions remain fixed. Section~\ref{sec:analysis} will prove the relationship between this orthogonalization procedure and residual minimization.

Let $\bar f=\varphi f$. The following stopping criterion is used for the iteration:
\begin{equation}
\Delta_j\leq\max\{\tau_1,\tau_1\Delta_0\},\qquad \Delta_j=\norm{\bar f-\bar{\mathcal L}u_j}_{L^2(\Omega)}.
\end{equation}
Here, $\Delta_0=\beta=\norm{\bar f-\bar{\mathcal L}u_0}_{L^2(\Omega)}$ is the initial residual norm of the iteration, and $\tau_1>0$ is the stopping tolerance. We take $\tau_1=10^{-15}$ in the numerical experiments below.

Algorithm~1 summarizes OI-GMRES for linear PDEs.

\begin{figure}[H]\centering
\begin{minipage}{\linewidth}\small
\hrule\vspace{4pt}
\textbf{Algorithm 1\quad OI-GMRES for linear PDEs with nonsymmetric operators}\par\vspace{3pt}\hrule\vspace{5pt}
\noindent\textbf{Input:} $\mathcal L,f,\varphi,u_0,m,\tau_1$.\\
\textbf{Output:} Approximate solution $u_j(x;\Theta_j)$.\par\smallskip
\begin{enumerate}[leftmargin=2.2em,itemsep=2pt,topsep=2pt]
\item Initialize $j\gets0$, $u_j\gets u_0$, $r_0\gets f-\mathcal Lu_0$, $\bar r_0\gets\varphi r_0$, $\beta\gets\norm{\bar r_0}_{L^2(\Omega)}$, $\Delta_0\gets\beta$; \textbf{if} $\Delta_0\leq\max\{\tau_1,\tau_1\Delta_0\}$, \textbf{return} $u_0$.
\item Set $q_1\gets r_0/\beta$, $\bar q_1\gets\bar r_0/\beta$.
\item \textbf{for} $j=1,\ldots,m$ \textbf{do}
\begin{enumerate}[label=(\alph*),leftmargin=2em,itemsep=2pt,topsep=2pt]
\item Form the auxiliary equation:
\[\begin{cases}\mathcal Lp=q_j,&x\in\Omega,\\p=0,&x\in\partial\Omega.\end{cases}\]
\item $\displaystyle\theta_j^*\gets\operatorname{Adam}_{\theta,c}\!\left[\norm{\mathcal LN(x;\theta,c)-q_j}_{L^2(\Omega)}^2\right]$ .
\item $c_j^*\gets\arg\min_{c\in\R^M}\norm{A_jc-b_j}_2$; $\theta_j\gets\theta_j^*$; $\hat p_j\gets\sum_{\ell=1}^M c_{j,\ell}^*\rho_\ell(x;\theta_j^*)$.
\item $p_j\gets\psi[\hat p_j]$; $r\gets\mathcal Lp_j$; $\bar r\gets\varphi r$.
\item \textbf{for} $i=1,\ldots,j$ \textbf{do}: $h_{ij}\gets\langle \bar q_i,\bar r\rangle$; $\bar r\gets\bar r-h_{ij}\bar q_i$; $r\gets r-h_{ij}q_i$.
\item $h_{j+1,j}\gets\norm{\bar r}_{L^2(\Omega)}$; $H_j\gets(h_{ik})_{1\leq i\leq j+1,\,1\leq k\leq j}$.
\item $y^{(j)}\gets\arg\min_{y\in\R^j}\norm{\beta e_1-H_jy}_2$; $u_j\gets u_0+P_jy^{(j)}$.
\item $\Delta_j\gets\norm{\bar f-\bar{\mathcal L}u_j}_{L^2(\Omega)}$; \textbf{if} $\Delta_j\leq\max\{\tau_1,\tau_1\Delta_0\}$, \textbf{return} $u_j$.
\item \textbf{if} $h_{j+1,j}=0$, \textbf{return} $u_j$; otherwise set $q_{j+1}\gets r/h_{j+1,j}$, $\bar q_{j+1}\gets\bar r/h_{j+1,j}$.
\end{enumerate}
\item \textbf{end for}; \textbf{return} $u_j$.
\end{enumerate}
\vspace{3pt}\hrule
\end{minipage}
\end{figure}

\subsection{Operator iteration method for nonlinear problems}
Consider the nonlinear problem with Dirichlet boundary conditions
\begin{equation}
\label{eq:nonlinear-model}
\begin{cases}
\mathcal{L}u=\mathcal{T}u+\mathcal{N}u=f, & x\in\Omega,\\
u=g, & x\in\partial\Omega.
\end{cases}
\end{equation}
Here, $\mathcal{L}$ is the full differential operator with linear part $\mathcal{T}$ and nonlinear part $\mathcal{N}$, and $f$ and $g$ are the given source and boundary terms, respectively. Starting from an initial function $u^{(0)}$ satisfying the boundary conditions, we progressively construct a sequence of approximate solutions $\{u^{(k)}\}_{k\geq 0}$ to approximate the exact solution, where the superscript $k$ denotes the nonlinear iteration index. At iteration $k$ ($k\geq1$), given the current approximate solution $u^{(k-1)}$, write the approximate solution at the next step as $u^{(k)}=u^{(k-1)}+\delta u^{(k)}$ and substitute it into equation~\eqref{eq:nonlinear-model}. Below, we consider how to obtain a linear correction equation for $\delta u^{(k)}$. In this paper, we use Picard and Newton iterations, respectively, for linearization, and then use OI-GMRES to solve the corresponding linear correction equations.

First, consider Picard linearization.
Given the approximate solution $u^{(k-1)}$, express the nonlinear term in the form $\mathcal{N}u=\mathcal{A}(u)u+\mathcal{B}(u)$, which is not unique,
and approximate $\mathcal{A}(u^{(k)})u^{(k)}+\mathcal{B}(u^{(k)})$ by $\mathcal{A}(u^{(k-1)})u^{(k)}+\mathcal{B}(u^{(k-1)})$.
This gives the following linear correction equation:
\begin{equation}
\label{eq:nonlinear-picard-step}
\begin{cases}
\begin{aligned}[t]
\mathcal{T}\,\delta u^{(k)}
+\mathcal{A}(u^{(k-1)})\,\delta u^{(k)}
&= f-\mathcal{T}u^{(k-1)}\\
&\quad-\mathcal{A}(u^{(k-1)})\,u^{(k-1)}-\mathcal{B}(u^{(k-1)}),
\end{aligned} & x\in\Omega,\\
\delta u^{(k)}=0, & x\in\partial\Omega.
\end{cases}
\end{equation}

Next, consider Newton linearization.
Given the approximate solution $u^{(k-1)}$, we approximate the nonlinear increment
$\mathcal{N}(u^{(k-1)}+\delta u^{(k)})-\mathcal{N}u^{(k-1)}$
by $\mathcal{N}'(u^{(k-1)})[\delta u^{(k)}]$, where $\mathcal{N}'(u^{(k-1)})$ is the
Fr\'{e}chet derivative of $\mathcal{N}$ at $u^{(k-1)}$. This gives the following linear correction equation:
\begin{equation}
\label{eq:nonlinear-newton-step}
\begin{cases}
\mathcal{T}\,\delta u^{(k)}
+\mathcal{N}'(u^{(k-1)})[\delta u^{(k)}]
= f-\mathcal{T}u^{(k-1)}-\mathcal{N}u^{(k-1)}, & x\in\Omega,\\
\delta u^{(k)}=0, & x\in\partial\Omega.
\end{cases}
\end{equation}
The following stopping criterion is used for the nonlinear iteration:
\begin{equation}
D_k\leq\max\{\tau_2,\tau_2D_1\},\qquad D_k=\max|\delta u^{(k)}|.
\end{equation}
Here, $D_1=\max|\delta u^{(1)}|$ is the maximum correction magnitude in the first nonlinear iteration and remains fixed throughout the nonlinear iteration, and $\tau_2>0$ is the stopping tolerance for the nonlinear iteration. We take $\tau_2=10^{-15}$ in the numerical experiments below.

Algorithm~2 summarizes the nonlinear iteration, with $K$ denoting its maximum iteration count.
\begin{figure}[H]\centering
\begin{minipage}{\linewidth}\small
\hrule\vspace{4pt}
\textbf{Algorithm 2\quad OI-GMRES for nonlinear PDEs}\par\vspace{3pt}\hrule\vspace{5pt}
\noindent\textbf{Input:} $\mathcal T,\mathcal N,f,\varphi,u^{(0)}$ ($u^{(0)}|_{\partial\Omega}=g$), $K,\tau_1,\tau_2$.\\
\textbf{Output:} Approximate solution $u^{(k)}$.\par\smallskip
\begin{enumerate}[leftmargin=2.2em,itemsep=2pt,topsep=2pt]
\item \textbf{for} $k=1,\ldots,K$ \textbf{do}
\begin{enumerate}[label=(\alph*),leftmargin=2em,itemsep=2pt,topsep=2pt]
\item Use $u^{(k-1)}$ to obtain the linear correction equation~\eqref{eq:nonlinear-picard-step} or~\eqref{eq:nonlinear-newton-step}, and solve it by Algorithm~1 to obtain $\delta u^{(k)}$.
\item $u^{(k)}\gets u^{(k-1)}+\delta u^{(k)}$; $D_k\gets\max|\delta u^{(k)}|$.
\item \textbf{if} $D_k\leq\max\{\tau_2,\tau_2 D_1\}$, \textbf{return} $u^{(k)}$.
\end{enumerate}
\item \textbf{end for}; \textbf{return} $u^{(K)}$.
\end{enumerate}
\vspace{3pt}\hrule
\end{minipage}
\end{figure}

\section{Theoretical analysis}\label{sec:analysis}
This section first analyzes the properties of boundary correction and its error estimates. We then use the orthonormality of the functions $\bar q_i$, the corresponding matrix relation, and the norm-preserving property to establish the equivalence between the equation residual and the residual of the small-scale least-squares problem. We further analyze the uniqueness of the combination coefficients, the linear independence of the basis functions, and the property that the equation residual does not increase as the number of iterations increases.

We first prove that boundary correction enforces the homogeneous boundary conditions exactly and give an interior error estimate after the correction. Let $V_0=\{v\in C^s(\overline\Omega):v|_{\partial\Omega}=0\}$ be the function space satisfying homogeneous boundary conditions, where $s$ is an integer no smaller than the differential order of $\mathcal L$.
We have the following lemma.
\begin{lemma}
Let $\Omega=(0,1)$ or $\Omega=(0,1)^2$, and let $\psi$ be the corresponding boundary correction operator in Section~\ref{sec:boundary}.
For the $j$th auxiliary equation, denote its approximate solution by $\hat p_j(x;\theta_j)$ and the basis function after boundary correction by $p_j(x;\theta_j)$. Let the target correction function be $w_*\in V_0$, and suppose that
$\hat p_j\in C^s(\overline\Omega)$ satisfies
\begin{equation}
\|\hat p_j-w_*\|_{L^\infty(\overline\Omega)}\leq\varepsilon.
\end{equation}
For $\Omega=(0,1)$ and $\Omega=(0,1)^2$, respectively, we have
\begin{equation}
\|p_j-w_*\|_{L^\infty(\overline\Omega)}
\leq 2\varepsilon,
\qquad
\|p_j-w_*\|_{L^\infty(\overline\Omega)}
\leq 4\varepsilon.
\end{equation}
\end{lemma}

\begin{proof}
Let $e_j=\hat p_j-w_*$. Since $w_*$ is zero on the boundary, boundary correction does not change $w_*$, and since $\psi$ is linear, $p_j-w_*=\psi[e_j]$. By the construction in Section~\ref{sec:boundary}, $p_j$ is zero on the boundary; interpolation of the endpoint values and boundary traces preserves the required continuous differentiability, so $p_j\in V_0$.

When $d=1$, equation~\eqref{eq:shift1d} and $\|e_j\|_{L^\infty}\le\varepsilon$ give, for any $x\in[0,1]$,
\[
|p_j(x;\theta_j)-w_*(x)|=|e_j(x)-(1-x)e_j(0)-xe_j(1)|
\le\varepsilon+(1-x)\varepsilon+x\varepsilon=2\varepsilon.
\]
When $d=2$, let
\[
\begin{aligned}
(T_xe_j)(x,y)&=e_j(x,y)-(1-x)e_j(0,y)-xe_j(1,y),\\
(T_ye_j)(x,y)&=e_j(x,y)-(1-y)e_j(x,0)-ye_j(x,1).
\end{aligned}
\]
Equation~\eqref{eq:shift2d} can be written as $\psi[e_j]=T_yT_xe_j$. For any continuous function $v$, since the interpolation coefficients are nonnegative and sum to 1, we obtain
\[\|T_xv\|_{L^\infty}\le2\|v\|_{L^\infty},\qquad
\|T_yv\|_{L^\infty}\le2\|v\|_{L^\infty}.\]
Therefore, $\|p_j-w_*\|_{L^\infty}=\|T_yT_xe_j\|_{L^\infty}\le4\|e_j\|_{L^\infty}\le4\varepsilon$. This completes the proof.
\end{proof}

The basis functions $p_j$ satisfy the homogeneous boundary conditions after boundary correction. We next prove the orthonormality of the functions $\bar q_i$.

\begin{lemma}\label{lem:orth}
If $\beta>0$ and the first $j$ subdiagonal entries satisfy $h_{i+1,i}>0$ ($i=1,\ldots,j$), then the generated functions satisfy
\[
\langle \bar q_i(x;\Theta_{i-1}),\bar q_\ell(x;\Theta_{\ell-1})\rangle=\delta_{i\ell},\qquad 1\le i,\ell\le j+1.
\]
where $\delta_{i\ell}$ is the Kronecker delta.
\end{lemma}
\begin{proof}
By the definitions of the initial function and $\beta$, when $\beta>0$,
\[
\|\bar q_1(x;\Theta_0)\|_{L^2(\Omega)}
=\frac{\|\varphi(f-\mathcal Lu_0)\|_{L^2(\Omega)}}{\beta}=1.
\]
Assume that the statement holds for $j$, that is, $\bar q_1(x;\Theta_0),\ldots,\bar q_j(x;\Theta_{j-1})$ are orthonormal. We now prove that the statement also holds for $j+1$. For any $i=1,\ldots,j$, equation~\eqref{eq:mgs} and the orthogonality of the existing functions give
\[
\begin{aligned}
h_{ij}
&=\langle \bar q_i(x;\Theta_{i-1}),\,
\bar{\mathcal L}p_j(x;\theta_j)-\sum_{\ell=1}^{i-1}h_{\ell j}\bar q_\ell(x;\Theta_{\ell-1})\rangle\\
&=\langle \bar q_i(x;\Theta_{i-1}),\bar{\mathcal L}p_j(x;\theta_j)\rangle.
\end{aligned}
\]
After the orthogonalization at step $j$ is completed, for any $i=1,\ldots,j$, we have
\[
\begin{aligned}
&\langle \bar q_i(x;\Theta_{i-1}),\,
\bar{\mathcal L}p_j(x;\theta_j)-\sum_{\ell=1}^{j}h_{\ell j}\bar q_\ell(x;\Theta_{\ell-1})\rangle\\
&\quad=\langle \bar q_i(x;\Theta_{i-1}),\bar{\mathcal L}p_j(x;\theta_j)\rangle
-\sum_{\ell=1}^{j}h_{\ell j}\delta_{i\ell}
=h_{ij}-h_{ij}=0.
\end{aligned}
\]
Therefore, the function after orthogonalization is orthogonal to all $j$ existing orthogonal functions. The definition of $\bar q_{j+1}(x;\Theta_j)$ shows that $\bar q_{j+1}(x;\Theta_j)$ is orthogonal to all existing orthogonal functions and that $\|\bar q_{j+1}(x;\Theta_j)\|_{L^2(\Omega)}=1$. Thus, the statement also holds for $j+1$.
This proves the lemma.
\end{proof}

The above recursion has generated a set of orthogonal functions. Next, we establish the relation between the set of basis functions and the set of orthogonal functions.

\begin{lemma}
Under the assumptions of Lemma~\ref{lem:orth},
\begin{equation}\bar{\mathcal L}P_j(x;\Theta_j)=\bar Q_{j+1}(x;\Theta_j)H_j.\end{equation}
Here, $P_j(x;\Theta_j)$ and $\bar Q_{j+1}(x;\Theta_j)$ are arrays of function columns, and $H_j\in\mathbb R^{(j+1)\times j}$ is an upper Hessenberg matrix. Multiplication of an array of function columns by a coefficient vector represents the corresponding linear combination of functions.
\end{lemma}
\begin{proof}
Modified Gram--Schmidt orthogonalization gives
\[\bar{\mathcal L}p_j(x;\theta_j)-\sum_{i=1}^j h_{ij}\bar q_i(x;\Theta_{i-1})=h_{j+1,j}\bar q_{j+1}(x;\Theta_{j}).\]
Rearranging yields
\[\bar{\mathcal L}p_j(x;\theta_j)=\sum_{i=1}^{j+1}h_{ij}\bar q_i(x;\Theta_{i-1}).\]
Collecting the columns and setting $h_{ij}=0$ when $i>j+1$ gives the relation.
\end{proof}

The relation between the set of basis functions and the set of orthogonal functions has been established. Next, we prove the norm-preserving property of the set of orthogonal functions.

\begin{lemma}\label{lem:isometry}
Under the assumptions of Lemma~\ref{lem:orth}, for any $z\in\R^{j+1}$, we have
\[\norm{\bar Q_{j+1}(x;\Theta_j)z}_{L^2(\Omega)}=\norm{z}_2.\]
\end{lemma}
\begin{proof}
By Lemma~\ref{lem:orth}, the columns of $\bar Q_{j+1}(x;\Theta_j)$ are orthonormal, that is, $\norm{\bar q_i(x;\Theta_{i-1})}_{L^2(\Omega)}=1$, and, when $i\ne k$,
\[\langle \bar q_i(x;\Theta_{i-1}),\bar q_k(x;\Theta_{k-1})\rangle=0.\]
For $z=(z_1,\ldots,z_{j+1})^T$, the linear combination of functions gives
\[\bar Q_{j+1}(x;\Theta_j)z=\sum_{i=1}^{j+1}z_i\bar q_i(x;\Theta_{i-1}).\]
We obtain
\[\begin{aligned}\norm{\bar Q_{j+1}(x;\Theta_j)z}_{L^2(\Omega)}^2&=\sum_{i=1}^{j+1}z_i^2\norm{\bar q_i(x;\Theta_{i-1})}_{L^2(\Omega)}^2
\\&\quad+2\sum_{1\leq i<k\leq j+1}z_iz_k \langle \bar q_i(x;\Theta_{i-1}),\bar q_k(x;\Theta_{k-1})\rangle.\end{aligned}\]
All cross terms are zero, and the squared norm of each orthogonal function is 1. Therefore,
\[\norm{\bar Q_{j+1}(x;\Theta_j)z}_{L^2(\Omega)}^2=\sum_{i=1}^{j+1}z_i^2=\norm{z}_2^2.\]
This proves the lemma.
\end{proof}

We will use the property that the set of orthogonal functions preserves the Euclidean norm of a coefficient vector in the proofs below. Next, we derive the procedure for converting the equation residual into a small-scale algebraic residual.

\begin{theorem}\label{prop:residual}
Under the assumptions of Lemma~\ref{lem:orth}, for any $y\in\R^j$, the equation residual of the function combination $u_0(x)+P_j(x;\Theta_j)y$ satisfies
\begin{equation}
\bar f-\bar{\mathcal L}(u_0(x)+P_j(x;\Theta_j)y)=\bar Q_{j+1}(x;\Theta_j)(\beta e_1-H_jy)
\end{equation}
and
\begin{equation}
\norm{\bar f-\bar{\mathcal L}(u_0(x)+P_j(x;\Theta_j)y)}_{L^2(\Omega)}=\norm{\beta e_1-H_jy}_2.
\end{equation}
\end{theorem}
\begin{proof}
By $\bar{\mathcal L}=\varphi\mathcal L$ and $\bar r_0=\varphi(f-\mathcal Lu_0)=\beta\bar q_1(x;\Theta_0)$, for any $y\in\R^j$, the linearity of $\mathcal L$ gives
\[
\begin{aligned}
\bar f-\bar{\mathcal L}(u_0(x)+P_j(x;\Theta_j)y)
&=\varphi(f-\mathcal Lu_0)-\bar{\mathcal L}(P_j(x;\Theta_j)y)\\
&=\bar r_0-(\bar{\mathcal L}P_j(x;\Theta_j))y.
\end{aligned}
\]
\begin{sloppypar}
Since $\bar q_1(x;\Theta_0)$ is the first column of $\bar Q_{j+1}(x;\Theta_j)$, we have $\bar r_0=\bar Q_{j+1}(x;\Theta_j)(\beta e_1)$, where $e_1\in\R^{j+1}$. By the orthogonal recursion in Section~\ref{sec:iteration}, for each column,

\end{sloppypar}\[
\bar{\mathcal L}p_k(x;\theta_k)=\sum_{i=1}^{k+1}h_{ik}\bar q_i(x;\Theta_{i-1}),\qquad k=1,\ldots,j.
\]
Hence, $\bar{\mathcal L}P_j(x;\Theta_j)=\bar Q_{j+1}(x;\Theta_j)H_j$. Substitution gives
\[
\begin{aligned}
\bar f-\bar{\mathcal L}(u_0(x)+P_j(x;\Theta_j)y)
&=\bar Q_{j+1}(x;\Theta_j)(\beta e_1)-(\bar{\mathcal L}P_j(x;\Theta_j))y\\
&=\bar Q_{j+1}(x;\Theta_j)(\beta e_1)-\bar Q_{j+1}(x;\Theta_j)H_jy\\
&=\bar Q_{j+1}(x;\Theta_j)(\beta e_1-H_jy).
\end{aligned}
\]
The norm-preserving property in Lemma~\ref{lem:isometry} further gives
\[
\norm{\bar f-\bar{\mathcal L}(u_0(x)+P_j(x;\Theta_j)y)}_{L^2(\Omega)}=\norm{\beta e_1-H_jy}_2.
\]
Therefore, computing the residual norm in the function space is equivalently converted into computing a vector norm in a low-dimensional algebraic space. That is, the originally expensive computation on the left-hand side is equivalently replaced by the very inexpensive computation on the right-hand side.
\end{proof}

Equation residual minimization has been converted into a small-scale least-squares problem. Next, we prove the uniqueness of the coefficients of this problem and the linear independence of the basis functions.

\begin{lemma}
If the first $j$ subdiagonal entries $h_{k+1,k}$ ($k=1,\ldots,j$) are all nonzero, then $H_j$ has full column rank, the coefficients of the outer least-squares problem are unique, and $p_1(x;\theta_1),\ldots,p_j(x;\theta_j)$ are linearly independent.
\end{lemma}
\begin{proof}
Let $z=(z_1,\ldots,z_j)^T\in\R^j$ satisfy $H_jz=0$. Since $H_j$ is upper Hessenberg, only $h_{j+1,j}$ can be nonzero in its last row. Thus,
\[h_{j+1,j}z_j=0.\]
Since $h_{j+1,j}\ne0$, we obtain $z_j=0$. Examining rows $j,j-1,\ldots,2$ successively and using the nonzero subdiagonal entries gives $z_{j-1}=\cdots=z_1=0$ step by step. Hence, $\ker H_j=\{0\}$, that is, $H_j$ has full column rank, and the least-squares coefficients are therefore unique.

If $P_j(x;\Theta_j)z=\sum_{k=1}^jz_kp_k(x;\theta_k)=0$, applying $\bar{\mathcal L}$ and using the above columnwise orthogonalization relation gives
\[
0=\bar{\mathcal L}(P_j(x;\Theta_j)z)=(\bar{\mathcal L}P_j(x;\Theta_j))z=\bar Q_{j+1}(x;\Theta_j)H_jz.
\]
By Lemma~\ref{lem:isometry}, $\norm{H_jz}_2=\norm{\bar Q_{j+1}(x;\Theta_j)H_jz}_{L^2(\Omega)}=0$. Since $H_j$ has full column rank, $z=0$ must hold. Therefore, $p_1(x;\theta_1),\ldots,p_j(x;\theta_j)$ are linearly independent.
\end{proof}

The above proof ensures that the coefficients are unique and the basis functions are linearly independent. Finally, we use the nestedness of the spaces to prove that the equation residual does not increase.

\begin{theorem}
In the above nondegenerate iteration, if every outer least-squares problem is solved exactly, then
\begin{equation}\norm{\bar f-\bar{\mathcal L}u_{j+1}(x;\Theta_{j+1})}_{L^2(\Omega)} \leq\norm{\bar f-\bar{\mathcal L}u_j(x;\Theta_j)}_{L^2(\Omega)}.\end{equation}
\end{theorem}
\begin{proof}
By equation~\eqref{eq:uj}, the approximation at step $j$ is $u_j(x;\Theta_j)=u_0(x)+P_j(x;\Theta_j)y^{(j)}$. Step $j+1$ retains the first $j$ basis functions and adds only $p_{j+1}(x;\theta_{j+1})$. Let
\[
\widetilde y=\begin{pmatrix}y^{(j)}\\0\end{pmatrix}\in\R^{j+1}.
\]
Then $P_{j+1}(x;\Theta_{j+1})\widetilde y=P_j(x;\Theta_j)y^{(j)}$, so $u_0(x)+P_{j+1}(x;\Theta_{j+1})\widetilde y=u_j(x;\Theta_j)$. That is, the approximation at step $j$ remains a feasible candidate at the next step.

Since the outer least-squares problem at step $j+1$ is solved exactly, and Theorem~\ref{prop:residual} shows that the small-scale residual norm equals the equation residual norm,
\[
\begin{aligned}
\norm{\bar f-\bar{\mathcal L}u_{j+1}(x;\Theta_{j+1})}_{L^2(\Omega)}
&=\min_{y\in\R^{j+1}}\norm{\bar f-\bar{\mathcal L}(u_0(x)+P_{j+1}(x;\Theta_{j+1})y)}_{L^2(\Omega)}\\
&\leq\norm{\bar f-\bar{\mathcal L}(u_0(x)+P_{j+1}(x;\Theta_{j+1})\widetilde y)}_{L^2(\Omega)}\\
&=\norm{\bar f-\bar{\mathcal L}u_j(x;\Theta_j)}_{L^2(\Omega)}.
\end{aligned}
\]
Therefore, adding basis functions does not increase the equation residual norm.
\end{proof}

\section{Numerical examples}\label{sec:experiments}
\subsection{Common parameter settings}
This section compares the performance of OI-GMRES, PINN, and SNN on four linear and six nonlinear examples. The three methods use the same sampling points for each example. The sample counts, training budgets, and network widths are specified with the individual examples; repeated settings are indicated by cross-reference. Both training and monitoring points are Gauss--Legendre points or their tensor products. Training points are used for training and least-squares fitting, whereas monitoring points are used to compute residuals and check stopping criteria. The independent validation points do not overlap with either set and are used only for error evaluation.

All three methods use single-hidden-layer sine networks. The hidden-layer weights and biases of OI-GMRES and SNN are initialized uniformly on $[-4,4)$; PINN uses Xavier normal weight initialization and zero biases, as in the comparison programs. The random seed is 1, and the Adam learning rate is $10^{-3}$.

PINN and SNN use FP64 throughout. In OI-GMRES, sampling point generation and network training use FP64; solving the inner least-squares problem and performing modified Gram--Schmidt orthogonalization use DD; the outer small-scale least-squares problem uses FP64; and computation of the combined solution, residuals, and errors uses DD. Here, DD refers to double-double precision arithmetic represented by two FP64 components.

When solving nonlinear problems, OI-GMRES and SNN first perform at most 5 Picard iterations, followed by at most 5 Newton iterations. OI-GMRES uses at most $k$ basis functions for the linear correction equation at iteration $k$. PINN does not use nonlinear iteration.

All three methods compute the relative $L^2$ error and the maximum absolute error at the independent validation points:
\begin{equation}
E_2=\left(\frac{\sum_{\ell=1}^{N}|u_h(x_\ell)-u_*(x_\ell)|^2}{\sum_{\ell=1}^{N}|u_*(x_\ell)|^2}\right)^{1/2},\qquad
\Einf=\max_{1\leq\ell\leq N}|u_h(x_\ell)-u_*(x_\ell)|.
\end{equation}
Here, $u_h$ is the numerical approximation obtained by the corresponding method, $u_*$ is the exact solution, and $N$ is the number of independent validation points. The error distribution plots use $|e|=|u_h(x_\ell)-u_*(x_\ell)|$ to denote the pointwise absolute error. For linear problems, the equation residual is $R=\norm{\bar f-\bar{\mathcal L}u_j}_{L^2(\Omega)}$; for nonlinear problems, the equation residual is $R=\norm{\bar f-\bar{\mathcal L}u^{(k)}}_{L^2(\Omega)}$.

For systems, the relative $L^2$ error sums the squared errors over all solution components, and $\Einf$ is the largest absolute component error over all validation points. The fluid iteration tables report weighted monitoring errors and residuals; their final comparison tables use only the independent validation points.

\subsection{Two-dimensional nonsymmetric tensor diffusion equation}\label{sec:case1}
Consider the following two-dimensional nonsymmetric tensor diffusion equation:
\begin{equation}\begin{cases}-\nabla\!\cdot(K\nabla u)=f,&(x,y)\in(-\tfrac12,\tfrac12)^2,\\u(\pm\tfrac12,y)=\pm y^2,\\u(x,\pm\tfrac12)=\tfrac14\sin(\pi x),\end{cases}\end{equation}
where the diffusion tensor is
\[
K(x,y)=\begin{pmatrix}1+x^2 & y\sin(\pi x)\\-y\sin(\pi x)&1+y^2/2\end{pmatrix}.
\]
The exact solution is $u_*=y^2\sin(\pi x)$, and $f=-\nabla\!\cdot(K\nabla u_*)$.
For related studies of this example, see reference~\cite{case4}.

The training, monitoring, and independent validation grids contain $64^2$, $128^2$, and $256^2$ points, respectively. OI-GMRES and independent SNN use 100 Adam steps per network training, while PINN uses 10000 Adam steps. OI-GMRES doubles its width from 4 to 2048 over at most ten directions; PINN and SNN both use width 128. The network has two independent input variables $(x,y)$.

Table~\ref{tab:case1} compares the numerical results of PINN, SNN, and OI-GMRES. The relative $L^2$ error and maximum absolute error of PINN are $7.1569\times10^{-2}$ and $1.6967\times10^{-2}$, respectively. The relative $L^2$ error and maximum absolute error of SNN are $2.5892\times10^{-8}$ and $1.4062\times10^{-8}$, respectively. The relative $L^2$ error and maximum absolute error of OI-GMRES are $1.7286\times10^{-16}$ and $6.0165\times10^{-17}$, respectively. In this example, the errors of OI-GMRES are lower than those of PINN and SNN.

\begin{table}[H]\centering\small\caption{Accuracy of PINN, SNN, and OI-GMRES for the 2D diffusion equation with a nonsymmetric tensor.}\label{tab:case1}\begin{tabular}{ccc}\toprule Method & $E_2$ & $\Einf$ \\ \midrule
PINN & $7.1569\times10^{-2}$ & $1.6967\times10^{-2}$ \\
SNN & $2.5892\times10^{-8}$ & $1.4062\times10^{-8}$ \\
OI-GMRES (ours) & $1.7286\times10^{-16}$ & $6.0165\times10^{-17}$ \\
\bottomrule\end{tabular}\end{table}

\begin{figure}[H]\centering\includegraphics[width=.90\linewidth]{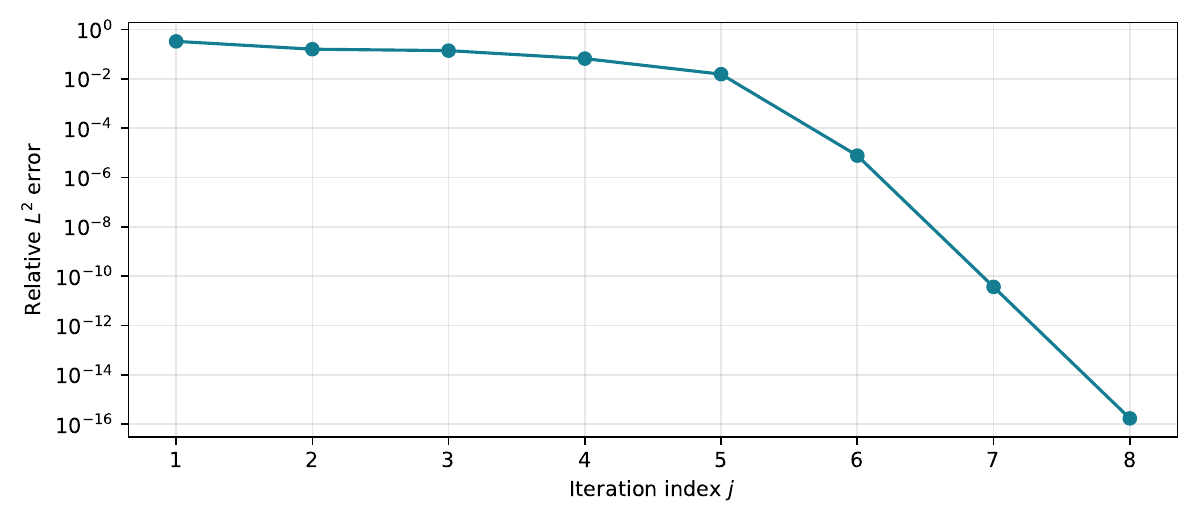}\caption{Relative $L^2$ error versus iteration index $j$ for the 2D diffusion equation with a nonsymmetric tensor.}\label{fig:conv1}\end{figure}

Table~\ref{tab:monitor1} reports the errors at the independent validation points and the equation residuals at the monitoring points, and Figure~\ref{fig:conv1} shows the relative $L^2$ error versus the number of iterations. The relative error decreases from $3.3426\times10^{-1}$ at the first iteration to $1.7286\times10^{-16}$ at the eighth iteration. The equation residual decreases from $4.088\times10^{-2}$ at the first iteration to $1.018\times10^{-16}$ at the eighth iteration. The eighth iteration satisfies the stopping criterion, so the iteration is terminated.

\begin{table}[H]\centering\small\caption{Errors and equation residuals versus iteration for the 2D diffusion equation with a nonsymmetric tensor.}\label{tab:monitor1}\begin{tabular}{cccc}\toprule Iteration index $j$ & $E_2$ & $\Einf$ & $R$ \\ \midrule
1 & $3.3426\times10^{-1}$ & $6.2118\times10^{-2}$ & $4.088\times10^{-2}$ \\
2 & $1.6058\times10^{-1}$ & $2.6492\times10^{-2}$ & $2.216\times10^{-2}$ \\
3 & $1.4058\times10^{-1}$ & $2.3913\times10^{-2}$ & $1.818\times10^{-2}$ \\
4 & $6.6647\times10^{-2}$ & $1.4990\times10^{-2}$ & $1.073\times10^{-2}$ \\
5 & $1.5599\times10^{-2}$ & $2.5916\times10^{-3}$ & $2.876\times10^{-3}$ \\
6 & $7.7806\times10^{-6}$ & $2.0343\times10^{-6}$ & $3.633\times10^{-6}$ \\
7 & $3.7077\times10^{-11}$ & $1.0485\times10^{-11}$ & $6.612\times10^{-11}$ \\
8 & $1.7286\times10^{-16}$ & $6.0165\times10^{-17}$ & $1.018\times10^{-16}$ \\
\bottomrule\end{tabular}\end{table}

\begin{figure}[H]\centering\includegraphics[width=.90\linewidth]{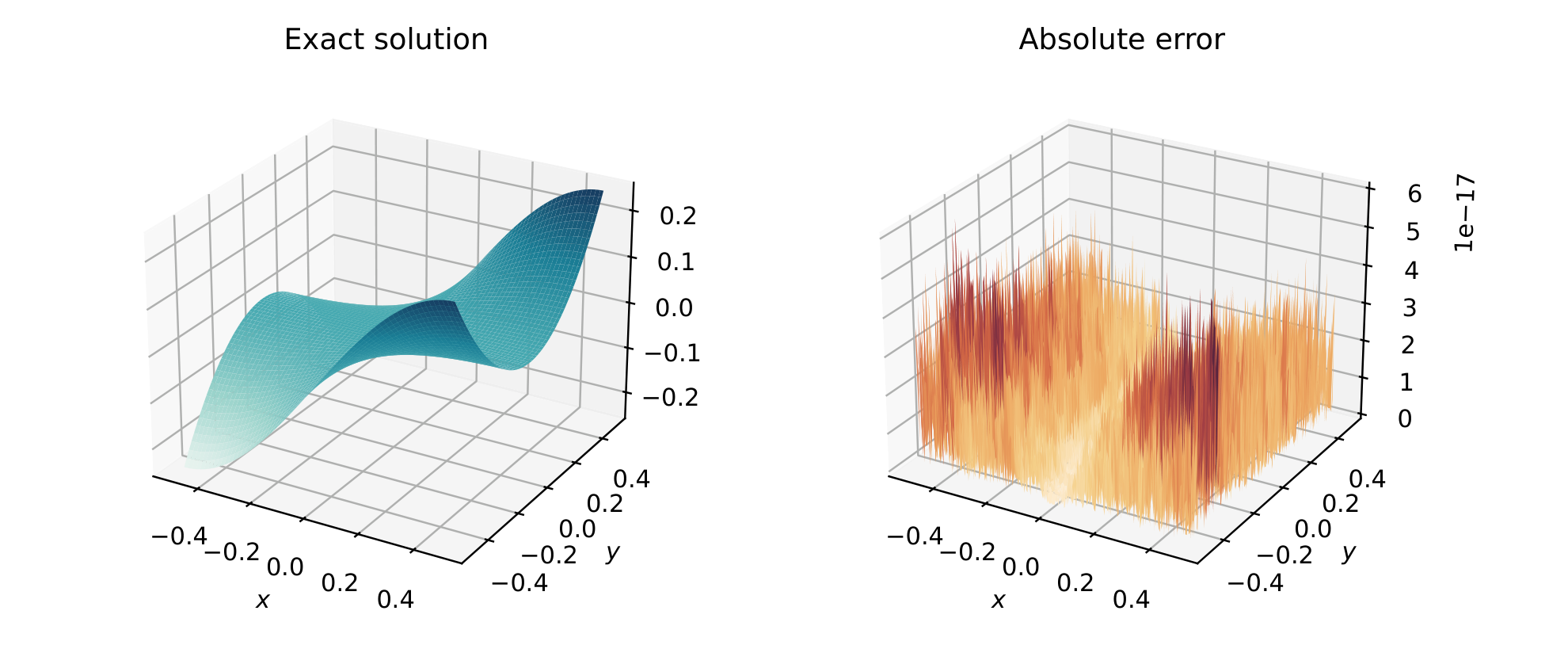}\caption{Exact solution (left) and absolute error (right) for the 2D diffusion equation with a nonsymmetric tensor.}\label{fig:field1}\end{figure}

Figure~\ref{fig:field1} shows the distributions of the exact solution and the final absolute error, respectively. The maximum absolute error is $6.0165\times10^{-17}$. This shows that OI-GMRES obtains a highly accurate approximate solution when solving the two-dimensional nonsymmetric tensor diffusion equation.

\FloatBarrier
\subsection{Two-dimensional convection--diffusion--reaction equation with variable coefficients}
This example examines a two-dimensional convection--diffusion--reaction equation with variable coefficients. The equation and boundary conditions are
\begin{equation}\begin{cases}-\varepsilon\Delta u+\boldsymbol\beta\!\cdot\nabla u+u=f,&(x,y)\in(0,1)^2,\\u=0,&(x,y)\in\partial\Omega,\end{cases}\end{equation}
where $\varepsilon=10^{-9}$, and the convection coefficient is
\[
\boldsymbol\beta(x,y)=\pi\sin[\pi(x+2y)]\begin{pmatrix}-2\\1\end{pmatrix}.
\]
The exact solution is $u_*=\sin(\pi x)\sin(\pi y)$, and $f=-\varepsilon\Delta u_*+\boldsymbol\beta\cdot\nabla u_*+u_*$.
For related studies of this example, see reference~\cite{case5}.

The sampling counts, network widths, and Adam step counts are the same as in Section~\ref{sec:case1}.

Table~\ref{tab:case2} compares the numerical results of PINN, SNN, and OI-GMRES. The relative $L^2$ error and maximum absolute error of PINN are $1.5444\times10^{-3}$ and $1.8505\times10^{-3}$, respectively. The relative $L^2$ error and maximum absolute error of SNN are $7.5546\times10^{-10}$ and $1.4302\times10^{-9}$, respectively. The relative $L^2$ error and maximum absolute error of OI-GMRES are $1.9632\times10^{-16}$ and $2.0810\times10^{-16}$, respectively. In this example, both errors of OI-GMRES are lower than those of PINN and SNN.

\begin{table}[H]\centering\small\caption{Accuracy of PINN, SNN, and OI-GMRES for the 2D convection--diffusion--reaction equation with variable coefficients.}\label{tab:case2}\begin{tabular}{ccc}\toprule Method & $E_2$ & $\Einf$ \\ \midrule
PINN & $1.5444\times10^{-3}$ & $1.8505\times10^{-3}$ \\
SNN & $7.5546\times10^{-10}$ & $1.4302\times10^{-9}$ \\
OI-GMRES (ours) & $1.9632\times10^{-16}$ & $2.0810\times10^{-16}$ \\
\bottomrule\end{tabular}\end{table}

\begin{figure}[H]\centering\includegraphics[width=.90\linewidth]{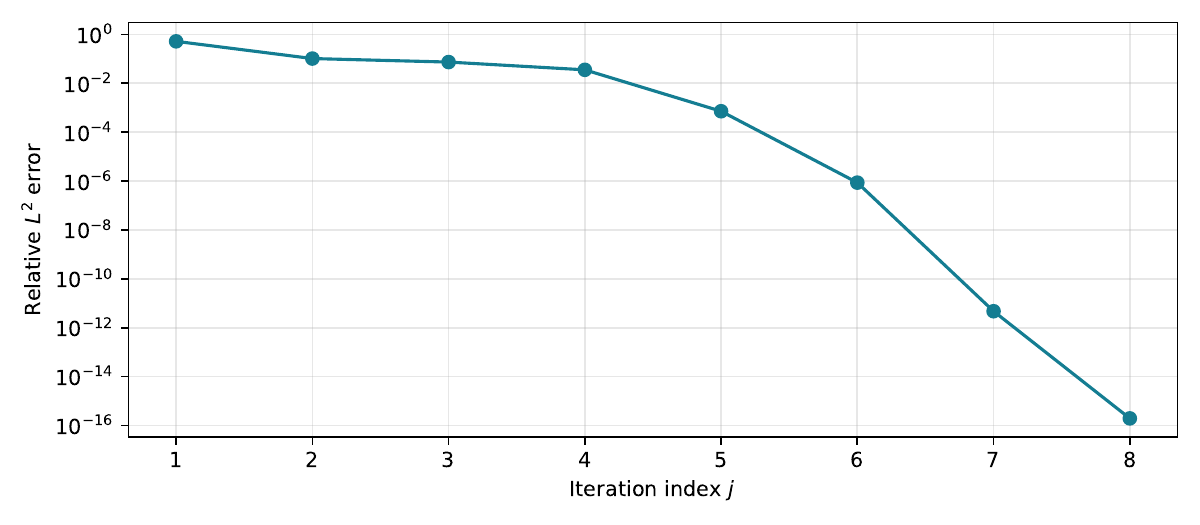}\caption{Relative $L^2$ error versus iteration index $j$ for the 2D convection--diffusion--reaction equation with variable coefficients.}\label{fig:conv2}\end{figure}

Table~\ref{tab:monitor2} reports the errors at the independent validation points and the equation residuals at the monitoring points, and Figure~\ref{fig:conv2} shows the relative $L^2$ error versus the number of iterations. The relative error decreases from $5.2014\times10^{-1}$ at the first iteration to $1.9632\times10^{-16}$ at the eighth iteration. The equation residual decreases from $1.514\times10^{-1}$ at the first iteration to $9.302\times10^{-17}$ at the eighth iteration. The eighth iteration satisfies the stopping criterion, so the iteration is terminated.

\begin{table}[H]\centering\small\caption{Errors and equation residuals versus iteration for the 2D convection--diffusion--reaction equation with variable coefficients.}\label{tab:monitor2}\begin{tabular}{cccc}\toprule Iteration index $j$ & $E_2$ & $\Einf$ & $R$ \\ \midrule
1 & $5.2014\times10^{-1}$ & $5.7435\times10^{-1}$ & $1.514\times10^{-1}$ \\
2 & $1.0287\times10^{-1}$ & $1.0162\times10^{-1}$ & $1.947\times10^{-2}$ \\
3 & $7.3909\times10^{-2}$ & $8.6606\times10^{-2}$ & $1.071\times10^{-2}$ \\
4 & $3.5608\times10^{-2}$ & $3.8390\times10^{-2}$ & $5.251\times10^{-3}$ \\
5 & $7.1959\times10^{-4}$ & $9.3826\times10^{-4}$ & $1.909\times10^{-4}$ \\
6 & $8.6482\times10^{-7}$ & $1.2719\times10^{-6}$ & $2.010\times10^{-7}$ \\
7 & $4.7446\times10^{-12}$ & $8.8667\times10^{-12}$ & $3.268\times10^{-12}$ \\
8 & $1.9632\times10^{-16}$ & $2.0810\times10^{-16}$ & $9.302\times10^{-17}$ \\
\bottomrule\end{tabular}\end{table}

\begin{figure}[H]\centering\includegraphics[width=.90\linewidth]{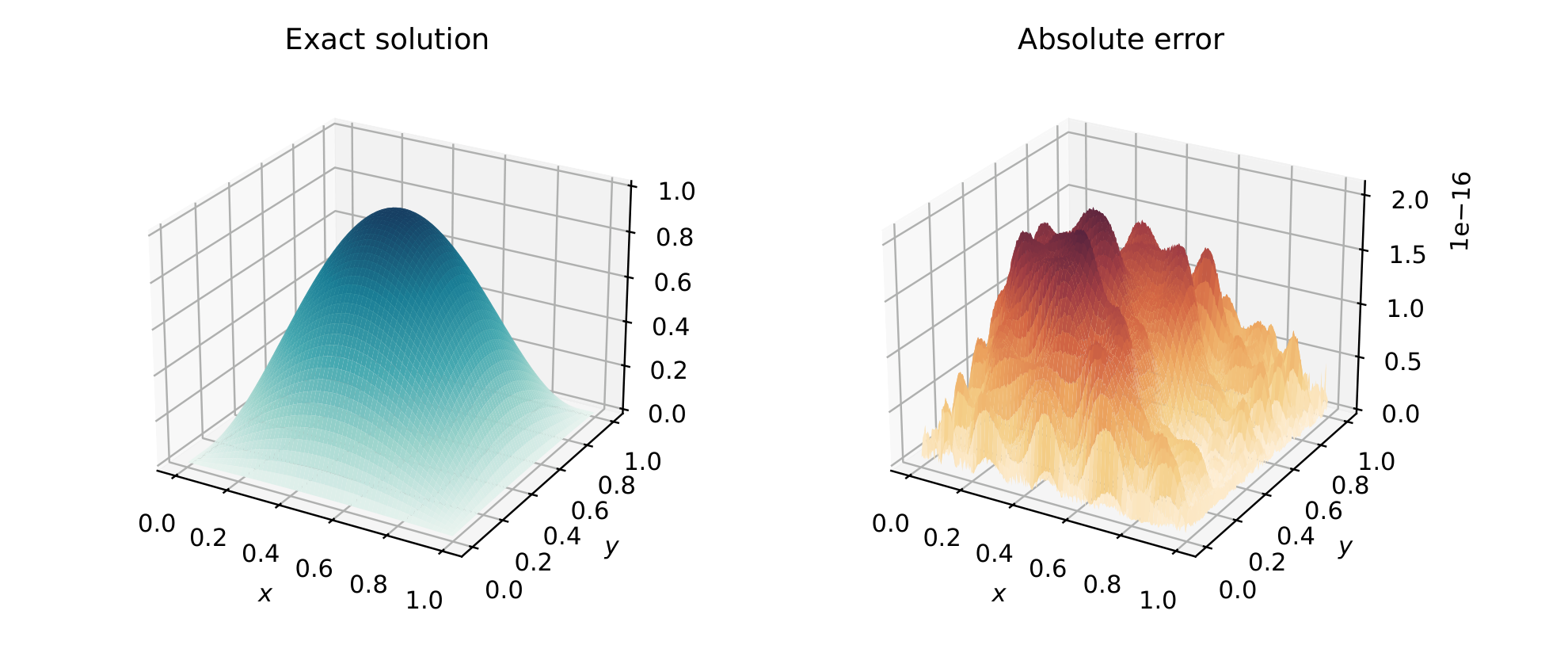}\caption{Exact solution (left) and absolute error (right) for the 2D convection--diffusion--reaction equation with variable coefficients.}\label{fig:field2}\end{figure}

Figure~\ref{fig:field2} shows the distributions of the exact solution and the final absolute error, respectively. The maximum absolute error is $2.0810\times10^{-16}$. This shows that OI-GMRES obtains a highly accurate approximate solution when solving the two-dimensional convection--diffusion--reaction equation with variable coefficients.

\FloatBarrier
\subsection{One-dimensional heat equation}
Consider the following one-dimensional heat equation:
\begin{equation}\begin{cases}-u_t+u_{xx}=(1-\pi^2)e^{-t}\sin(\pi x),&(x,t)\in(-1,1)\times(0,1],\\u(x,0)=\sin(\pi x),&x\in(-1,1),\\u(-1,t)=u(1,t)=0,&0<t\le1.\end{cases}\end{equation}
The exact solution is $u_*(x,t)=e^{-t}\sin(\pi x)$.
For related studies of this example, see reference~\cite{case6}.
For this time-dependent problem, normalize by setting $\xi=(x+1)/2$ and apply the boundary correction to the network output $v$:
\begin{equation}
\psi[v]=v(x,t)-v(x,0)-(1-\xi)[v(-1,t)-v(-1,0)]-\xi[v(1,t)-v(1,0)].
\end{equation}
This ensures that the basis function satisfies the boundary and initial conditions; the restricting function is $\varphi=\xi(1-\xi)t$.

The sampling counts, network widths, and Adam step counts are the same as in Section~\ref{sec:case1}. The network has two independent input variables $(x,t)$.

Table~\ref{tab:case3} compares the numerical results of PINN, SNN, and OI-GMRES. The relative $L^2$ error and maximum absolute error of PINN are $3.3076\times10^{-3}$ and $5.3044\times10^{-3}$, respectively. The relative $L^2$ error and maximum absolute error of SNN are $8.9902\times10^{-9}$ and $2.0371\times10^{-8}$, respectively. The relative $L^2$ error and maximum absolute error of OI-GMRES are $4.8312\times10^{-16}$ and $5.9400\times10^{-16}$, respectively. In this example, both errors of OI-GMRES are lower than those of PINN and SNN.

\begin{table}[H]\centering\small\caption{Accuracy of PINN, SNN, and OI-GMRES for the 1D heat equation.}\label{tab:case3}\begin{tabular}{ccc}\toprule Method & $E_2$ & $\Einf$ \\ \midrule
PINN & $3.3076\times10^{-3}$ & $5.3044\times10^{-3}$ \\
SNN & $8.9902\times10^{-9}$ & $2.0371\times10^{-8}$ \\
OI-GMRES (ours) & $4.8312\times10^{-16}$ & $5.9400\times10^{-16}$ \\
\bottomrule\end{tabular}\end{table}

\begin{figure}[H]\centering\includegraphics[width=.90\linewidth]{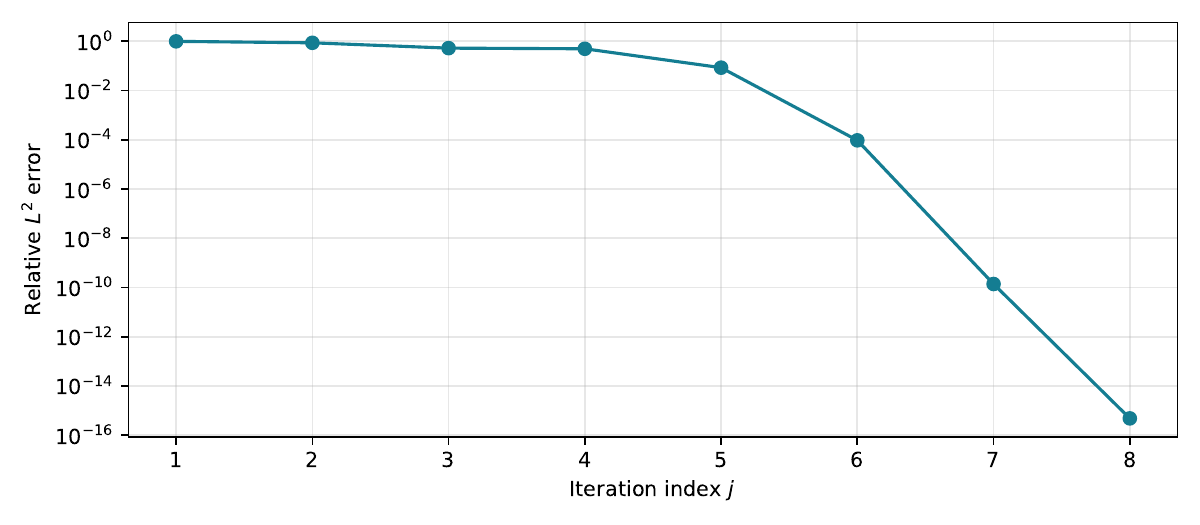}\caption{Relative $L^2$ error versus iteration index $j$ for the 1D heat equation.}\label{fig:conv3}\end{figure}

Table~\ref{tab:monitor3} reports the errors at the independent validation points and the equation residuals at the monitoring points, and Figure~\ref{fig:conv3} shows the relative $L^2$ error versus the number of iterations. The relative error decreases from $9.9036\times10^{-1}$ at the first iteration to $4.8312\times10^{-16}$ at the eighth iteration. The equation residual decreases from $5.144\times10^{-1}$ at the first iteration to $3.554\times10^{-16}$ at the eighth iteration. The eighth iteration satisfies the stopping criterion, so the iteration is terminated.

\begin{table}[H]\centering\small\caption{Errors and equation residuals versus iteration for the 1D heat equation.}\label{tab:monitor3}\begin{tabular}{cccc}\toprule Iteration index $j$ & $E_2$ & $\Einf$ & $R$ \\ \midrule
1 & $9.9036\times10^{-1}$ & $1.0433\times10^{0}$ & $5.144\times10^{-1}$ \\
2 & $8.6372\times10^{-1}$ & $9.8551\times10^{-1}$ & $4.599\times10^{-1}$ \\
3 & $5.2527\times10^{-1}$ & $6.3361\times10^{-1}$ & $2.927\times10^{-1}$ \\
4 & $4.9459\times10^{-1}$ & $6.2632\times10^{-1}$ & $2.540\times10^{-1}$ \\
5 & $8.4527\times10^{-2}$ & $1.0784\times10^{-1}$ & $4.301\times10^{-2}$ \\
6 & $9.4572\times10^{-5}$ & $1.2092\times10^{-4}$ & $1.574\times10^{-4}$ \\
7 & $1.3850\times10^{-10}$ & $2.4187\times10^{-10}$ & $4.686\times10^{-10}$ \\
8 & $4.8312\times10^{-16}$ & $5.9400\times10^{-16}$ & $3.554\times10^{-16}$ \\
\bottomrule\end{tabular}\end{table}

\begin{figure}[H]\centering\includegraphics[width=.90\linewidth]{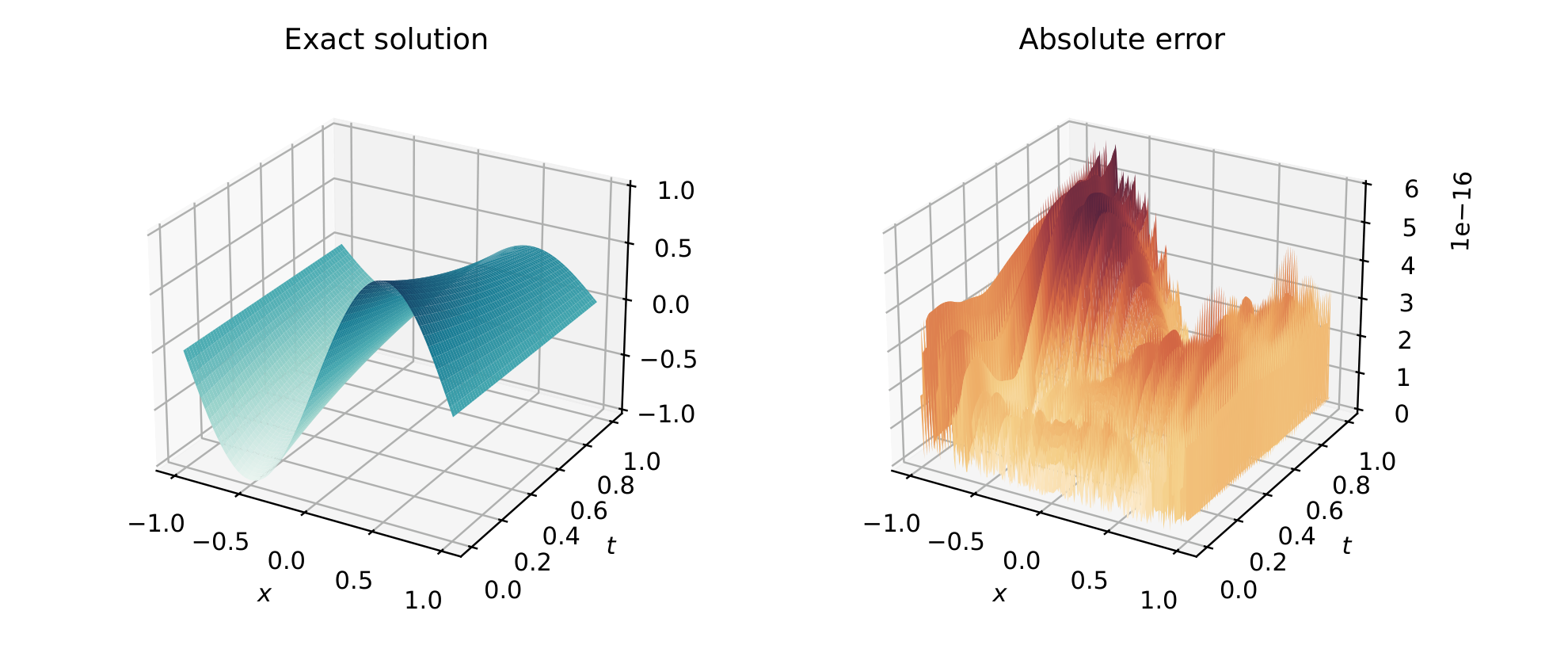}\caption{Exact solution (left) and absolute error (right) for the 1D heat equation.}\label{fig:field3}\end{figure}

Figure~\ref{fig:field3} shows the distributions of the exact solution and the final absolute error, respectively. The maximum absolute error is $5.9400\times10^{-16}$. This shows that OI-GMRES obtains a highly accurate approximate solution when solving the one-dimensional heat equation.

\FloatBarrier
\subsection{One-dimensional wave equation}
Consider the following one-dimensional wave equation:
\begin{equation}\begin{cases}u_{tt}-u_{xx}=0,&(x,t)\in(0,1)\times(0,1],\\u(x,0)=\sin(\pi x),\quad u_t(x,0)=0,&x\in(0,1),\\u(0,t)=u(1,t)=0,&0<t\le1.\end{cases}\end{equation}
The exact solution is $u_*(x,t)=\sin(\pi x)\cos(\pi t)$.
For related studies of this example, see reference~\cite{case7}.
For this time-dependent problem, apply the boundary correction to the network output $v$:
\begin{equation}
\begin{aligned}
\psi[v]={}&v(x,t)-v(x,0)-t v_t(x,0)\\
&-(1-x)[v(0,t)-v(0,0)-t v_t(0,0)]-x[v(1,t)-v(1,0)-t v_t(1,0)].
\end{aligned}
\end{equation}
This ensures that the basis function satisfies the boundary and initial conditions; the restricting function is $\varphi=x(1-x)t$.

The sampling counts, network widths, and Adam step counts are the same as in Section~\ref{sec:case1}. The network has two independent input variables $(x,t)$.

Table~\ref{tab:case4} compares the numerical results of PINN, SNN, and OI-GMRES. The relative $L^2$ error and maximum absolute error of PINN are $9.5017\times10^{-4}$ and $1.0856\times10^{-3}$, respectively. The relative $L^2$ error and maximum absolute error of SNN are $1.8146\times10^{-8}$ and $3.5287\times10^{-8}$, respectively. The relative $L^2$ error and maximum absolute error of OI-GMRES are $2.2005\times10^{-15}$ and $2.3673\times10^{-15}$, respectively. In this example, both errors of OI-GMRES are significantly lower than those of PINN and SNN.

\begin{table}[H]\centering\small\caption{Accuracy of PINN, SNN, and OI-GMRES for the 1D wave equation.}\label{tab:case4}\begin{tabular}{ccc}\toprule Method & $E_2$ & $\Einf$ \\ \midrule
PINN & $9.5017\times10^{-4}$ & $1.0856\times10^{-3}$ \\
SNN & $1.8146\times10^{-8}$ & $3.5287\times10^{-8}$ \\
OI-GMRES (ours) & $2.2005\times10^{-15}$ & $2.3673\times10^{-15}$ \\
\bottomrule\end{tabular}\end{table}

\begin{figure}[H]\centering\includegraphics[width=.90\linewidth]{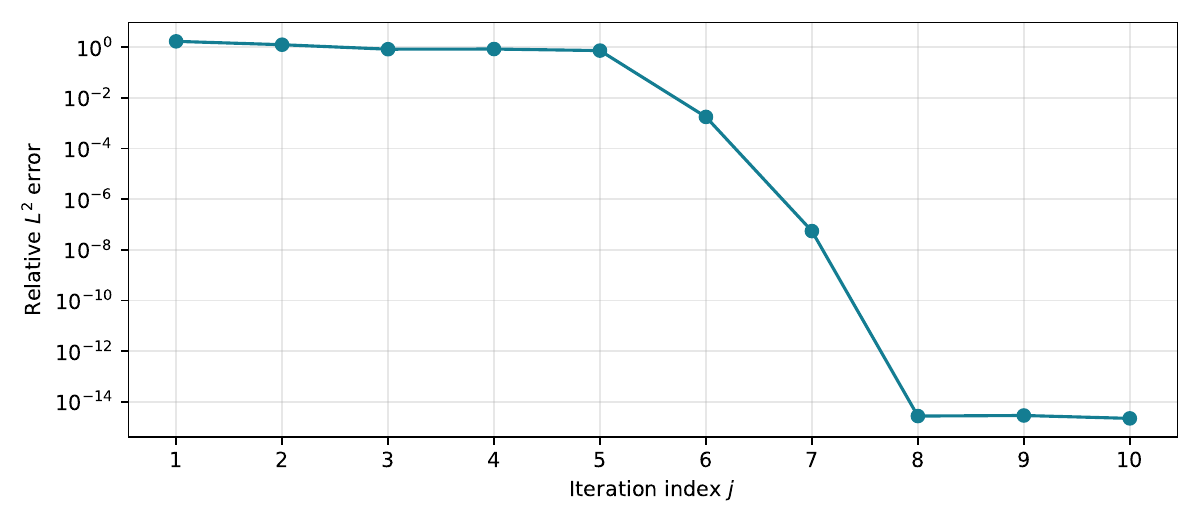}\caption{Relative $L^2$ error versus iteration index $j$ for the 1D wave equation.}\label{fig:conv4}\end{figure}

Table~\ref{tab:monitor4} reports the errors at the independent validation points and the equation residuals at the monitoring points, and Figure~\ref{fig:conv4} shows the relative $L^2$ error versus the number of iterations. The relative error decreases from $1.7108\times10^{0}$ at the first iteration to $2.2005\times10^{-15}$ at the tenth iteration. The equation residual decreases from $8.876\times10^{-1}$ at the first iteration to $3.356\times10^{-15}$ at the tenth iteration. The computation stops after the number of iterations reaches the specified maximum.

\begin{table}[H]\centering\small\caption{Errors and equation residuals versus iteration for the 1D wave equation.}\label{tab:monitor4}\begin{tabular}{cccc}\toprule Iteration index $j$ & $E_2$ & $\Einf$ & $R$ \\ \midrule
1 & $1.7108\times10^{0}$ & $1.9814\times10^{0}$ & $8.876\times10^{-1}$ \\
2 & $1.2606\times10^{0}$ & $1.3640\times10^{0}$ & $5.914\times10^{-1}$ \\
3 & $8.3776\times10^{-1}$ & $8.5316\times10^{-1}$ & $2.369\times10^{-1}$ \\
4 & $8.5074\times10^{-1}$ & $8.6728\times10^{-1}$ & $2.366\times10^{-1}$ \\
5 & $7.3885\times10^{-1}$ & $7.5304\times10^{-1}$ & $2.280\times10^{-1}$ \\
6 & $1.7734\times10^{-3}$ & $2.2362\times10^{-3}$ & $7.197\times10^{-3}$ \\
7 & $5.4920\times10^{-8}$ & $9.9952\times10^{-8}$ & $6.454\times10^{-7}$ \\
8 & $2.7218\times10^{-15}$ & $2.8321\times10^{-15}$ & $5.925\times10^{-15}$ \\
9 & $2.8632\times10^{-15}$ & $2.9854\times10^{-15}$ & $5.920\times10^{-15}$ \\
10 & $2.2005\times10^{-15}$ & $2.3673\times10^{-15}$ & $3.356\times10^{-15}$ \\
\bottomrule\end{tabular}\end{table}

\begin{figure}[H]\centering\includegraphics[width=.90\linewidth]{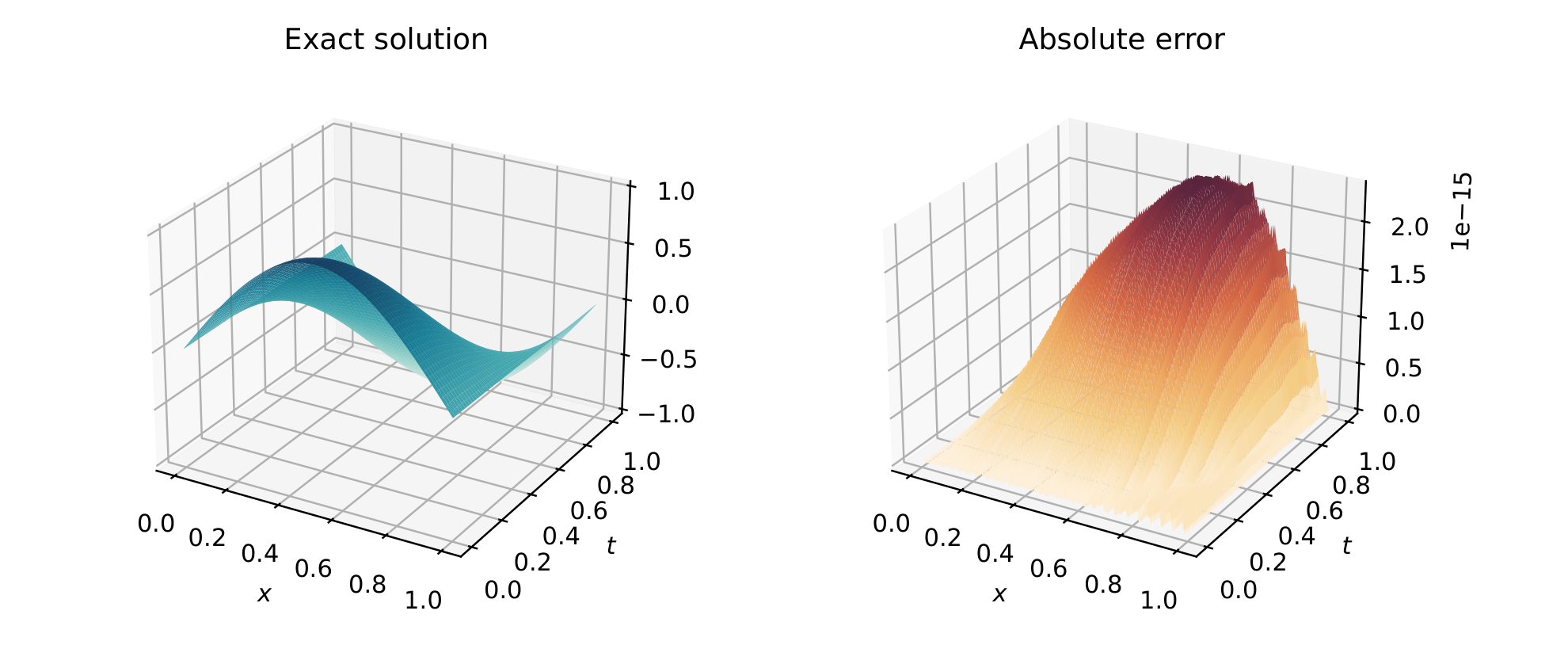}\caption{Exact solution (left) and absolute error (right) for the 1D wave equation.}\label{fig:field4}\end{figure}

Figure~\ref{fig:field4} shows the distributions of the exact solution and the final absolute error, respectively. The maximum absolute error is $2.3673\times10^{-15}$. This shows that OI-GMRES obtains a highly accurate approximate solution when solving the one-dimensional wave equation.

\FloatBarrier
\subsection{Two-dimensional steady Allen--Cahn equation}
Consider the following two-dimensional steady Allen--Cahn equation:
\begin{equation}\begin{cases}-\Delta u+u^3-u=f,&(x,y)\in(0,1)^2,\\u(0,y)=u(1,y)=0,\\u(x,0)=u(x,1)=\sin(2\pi x).\end{cases}\end{equation}
The exact solution is $u_*=\sin(2\pi x)\cos(2\pi y)$, and $f=u_*^3+(8\pi^2-1)u_*$.
For related studies of this example, see reference~\cite{case8}.

The sampling counts, network widths, and Adam step counts are the same as in Section~\ref{sec:case1}.

Table~\ref{tab:case5} compares the numerical results of PINN, SNN, and OI-GMRES. The relative $L^2$ error and maximum absolute error of PINN are $1.5047\times10^{-3}$ and $1.9018\times10^{-3}$, respectively. The relative $L^2$ error and maximum absolute error of SNN are $1.0966\times10^{-7}$ and $3.5700\times10^{-7}$, respectively. The relative $L^2$ error and maximum absolute error of OI-GMRES are $3.4335\times10^{-16}$ and $7.6334\times10^{-16}$, respectively. In this example, both errors of OI-GMRES are significantly lower than those of PINN and SNN.

\begin{table}[H]\centering\small\caption{Accuracy of PINN, SNN, and OI-GMRES for the 2D steady Allen--Cahn equation.}\label{tab:case5}\begin{tabular}{ccc}\toprule Method & $E_2$ & $\Einf$ \\ \midrule
PINN & $1.5047\times10^{-3}$ & $1.9018\times10^{-3}$ \\
SNN & $1.0966\times10^{-7}$ & $3.5700\times10^{-7}$ \\
OI-GMRES (ours) & $3.4335\times10^{-16}$ & $7.6334\times10^{-16}$ \\
\bottomrule\end{tabular}\end{table}

\begin{figure}[H]\centering\includegraphics[width=.90\linewidth]{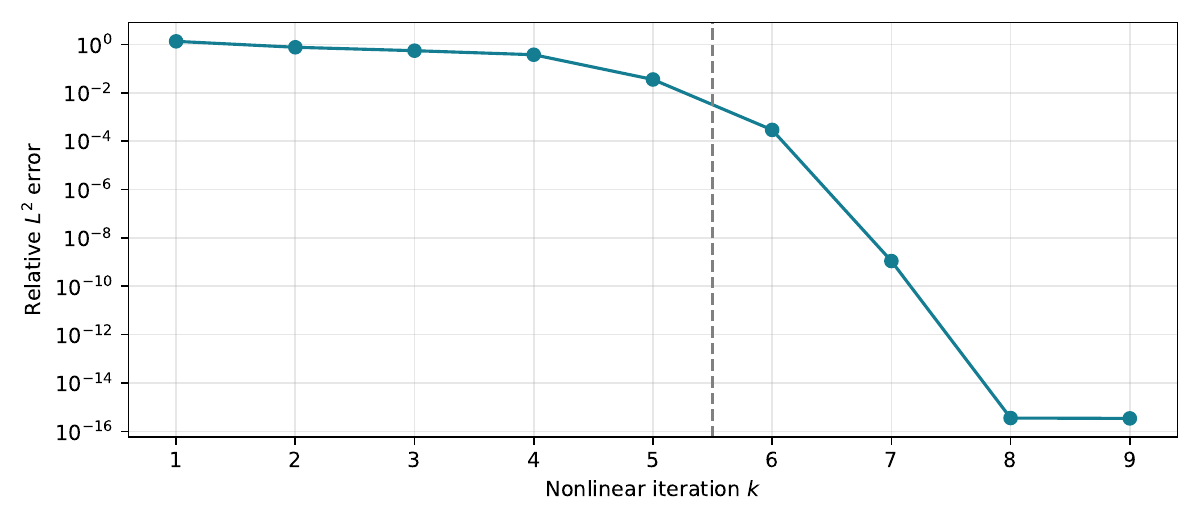}\caption{Relative $L^2$ error after each nonlinear iteration $k$ (left of the dashed line: Picard; right: Newton) for the 2D steady Allen--Cahn equation.}\label{fig:conv5}\end{figure}

Table~\ref{tab:monitor5} reports the errors at the independent validation points and the equation residuals at the monitoring points, and Figure~\ref{fig:conv5} shows the relative $L^2$ error versus the number of iterations. The relative error decreases from $1.3343\times10^{0}$ at the first nonlinear iteration to $3.4335\times10^{-16}$ at the ninth nonlinear iteration. The equation residual decreases from $1.600\times10^{0}$ at the first nonlinear iteration to $1.537\times10^{-15}$ at the ninth nonlinear iteration. The ninth nonlinear iteration satisfies the stopping criterion, so the iteration is terminated.

\begin{table}[H]\centering\small
\caption{Errors and equation residuals after each Picard and Newton iteration for the 2D steady Allen--Cahn equation.}\label{tab:monitor5}
\setlength{\tabcolsep}{2pt}\begin{tabular}{lcccc}\toprule Stage & Iteration index $k$ & $E_2$ & $\Einf$ & $R$ \\ \midrule
\multirow{5}{*}{Picard iteration} & 1 & $1.3343\times10^{0}$ & $1.5975\times10^{0}$ & $1.600\times10^{0}$ \\
 & 2 & $7.5983\times10^{-1}$ & $1.0232\times10^{0}$ & $7.690\times10^{-1}$ \\
 & 3 & $5.4836\times10^{-1}$ & $7.3319\times10^{-1}$ & $5.558\times10^{-1}$ \\
 & 4 & $3.7377\times10^{-1}$ & $3.9624\times10^{-1}$ & $4.373\times10^{-1}$ \\
 & 5 & $3.5339\times10^{-2}$ & $4.6306\times10^{-2}$ & $3.975\times10^{-2}$ \\
\midrule
\multirow{4}{*}{Newton iteration} & 6 & $2.9058\times10^{-4}$ & $4.8443\times10^{-4}$ & $6.443\times10^{-4}$ \\
 & 7 & $1.1003\times10^{-9}$ & $2.2437\times10^{-9}$ & $7.606\times10^{-9}$ \\
 & 8 & $3.5458\times10^{-16}$ & $7.4483\times10^{-16}$ & $1.672\times10^{-15}$ \\
 & 9 & $3.4335\times10^{-16}$ & $7.6334\times10^{-16}$ & $1.537\times10^{-15}$ \\
\bottomrule\end{tabular}
\end{table}

\begin{figure}[H]\centering\includegraphics[width=.90\linewidth]{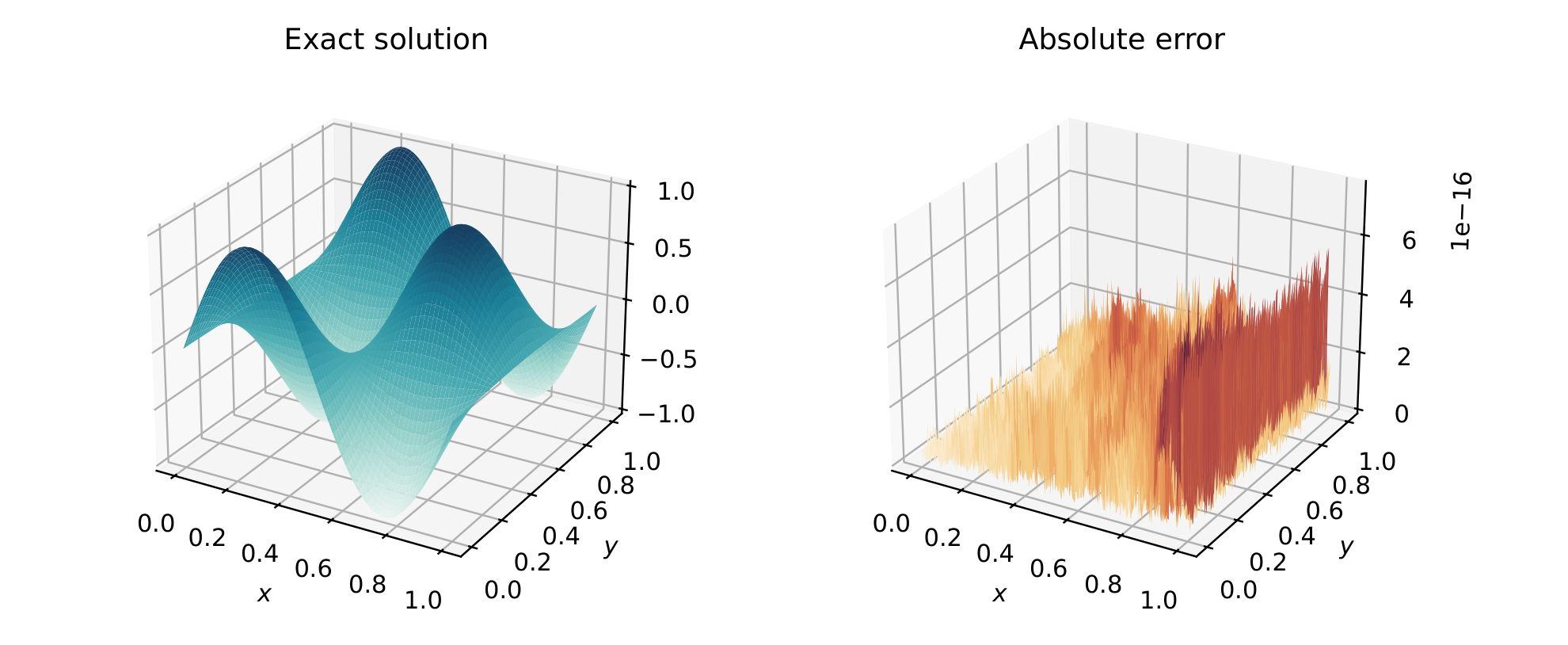}\caption{Exact solution (left) and absolute error (right) for the 2D steady Allen--Cahn equation.}\label{fig:field5}\end{figure}

Figure~\ref{fig:field5} shows the distributions of the exact solution and the final absolute error, respectively. The maximum absolute error is $7.6334\times10^{-16}$. This shows that OI-GMRES obtains a highly accurate approximate solution when solving the two-dimensional steady Allen--Cahn equation.

\FloatBarrier
\subsection{Two-dimensional asymmetric nonlinear flux equation}
Consider the following two-dimensional asymmetric nonlinear flux equation:
\begin{equation}\begin{cases}-\nabla\!\cdot(\kappa\nabla u)+\partial_x(\cos u)+\partial_y(e^u)=f,&(x,y)\in(0,1)^2,\\u(0,y)=0,\quad u(1,y)=\sin 3\cos(7y),\\u(x,0)=\sin(3x),\quad u(x,1)=\sin(3x)\cos 7.\end{cases}\end{equation}
The diffusion coefficient is $\kappa=2+\sin(5x-2y)$. The exact solution is $u_*=\sin(3x)\cos(7y)$, and the corresponding source term is $f=-\nabla\!\cdot(\kappa\nabla u_*)-\sin(u_*)\partial_xu_*+e^{u_*}\partial_yu_*$.
For related studies of this example, see reference~\cite{case9}.

The sampling counts, network widths, and Adam step counts are the same as in Section~\ref{sec:case1}.

Table~\ref{tab:case6} compares the numerical results of PINN, SNN, and OI-GMRES. The relative $L^2$ error and maximum absolute error of PINN are $1.8118\times10^{-3}$ and $3.1605\times10^{-3}$, respectively. The relative $L^2$ error and maximum absolute error of SNN are $1.3805\times10^{-8}$ and $5.0369\times10^{-8}$, respectively. The relative $L^2$ error and maximum absolute error of OI-GMRES are $3.2492\times10^{-16}$ and $6.4059\times10^{-16}$, respectively. It can be seen that both errors of OI-GMRES are significantly lower than those of PINN and SNN.

\begin{table}[H]\centering\small\caption{Accuracy of PINN, SNN, and OI-GMRES for the 2D asymmetric nonlinear flux equation.}\label{tab:case6}\begin{tabular}{ccc}\toprule Method & $E_2$ & $\Einf$ \\ \midrule
PINN & $1.8118\times10^{-3}$ & $3.1605\times10^{-3}$ \\
SNN & $1.3805\times10^{-8}$ & $5.0369\times10^{-8}$ \\
OI-GMRES (ours) & $3.2492\times10^{-16}$ & $6.4059\times10^{-16}$ \\
\bottomrule\end{tabular}\end{table}

\begin{figure}[H]\centering\includegraphics[width=.90\linewidth]{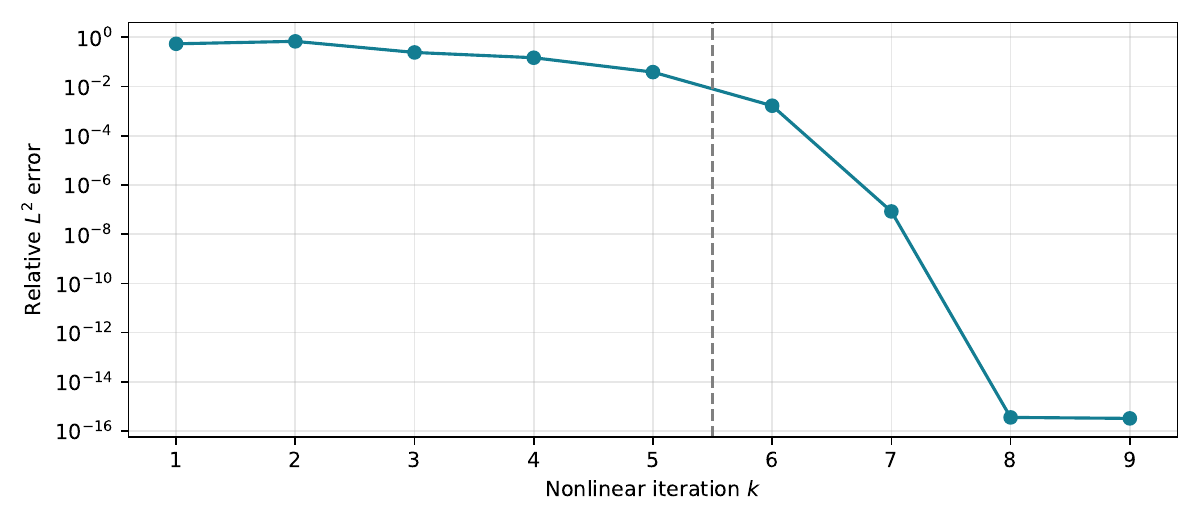}\caption{Relative $L^2$ error after each nonlinear iteration $k$ (left of the dashed line: Picard; right: Newton) for the 2D asymmetric nonlinear flux equation.}\label{fig:conv6}\end{figure}

Table~\ref{tab:monitor6} reports the errors at the independent validation points and the equation residuals at the monitoring points, and Figure~\ref{fig:conv6} shows the relative $L^2$ error versus the number of iterations. The relative error decreases from $5.4575\times10^{-1}$ at the first nonlinear iteration to $3.2492\times10^{-16}$ at the ninth nonlinear iteration. The equation residual decreases from $1.552\times10^{0}$ at the first nonlinear iteration to $1.018\times10^{-14}$ at the ninth nonlinear iteration. The ninth nonlinear iteration satisfies the stopping criterion, so the iteration is terminated.

\begin{table}[H]\centering\small
\caption{Errors and equation residuals after each Picard and Newton iteration for the 2D asymmetric nonlinear flux equation.}\label{tab:monitor6}
\setlength{\tabcolsep}{2pt}\begin{tabular}{lcccc}\toprule Stage & Iteration index $k$ & $E_2$ & $\Einf$ & $R$ \\ \midrule
\multirow{5}{*}{Picard iteration} & 1 & $5.4575\times10^{-1}$ & $7.0542\times10^{-1}$ & $1.552\times10^{0}$ \\
 & 2 & $6.8643\times10^{-1}$ & $7.2885\times10^{-1}$ & $1.415\times10^{0}$ \\
 & 3 & $2.4297\times10^{-1}$ & $3.2682\times10^{-1}$ & $6.771\times10^{-1}$ \\
 & 4 & $1.4830\times10^{-1}$ & $2.4455\times10^{-1}$ & $4.164\times10^{-1}$ \\
 & 5 & $3.8588\times10^{-2}$ & $6.6051\times10^{-2}$ & $1.283\times10^{-1}$ \\
\midrule
\multirow{4}{*}{Newton iteration} & 6 & $1.6599\times10^{-3}$ & $3.1165\times10^{-3}$ & $7.147\times10^{-3}$ \\
 & 7 & $8.3767\times10^{-8}$ & $1.4898\times10^{-7}$ & $2.167\times10^{-6}$ \\
 & 8 & $3.5630\times10^{-16}$ & $6.5707\times10^{-16}$ & $1.217\times10^{-14}$ \\
 & 9 & $3.2492\times10^{-16}$ & $6.4059\times10^{-16}$ & $1.018\times10^{-14}$ \\
\bottomrule\end{tabular}
\end{table}

\begin{figure}[H]\centering\includegraphics[width=.90\linewidth]{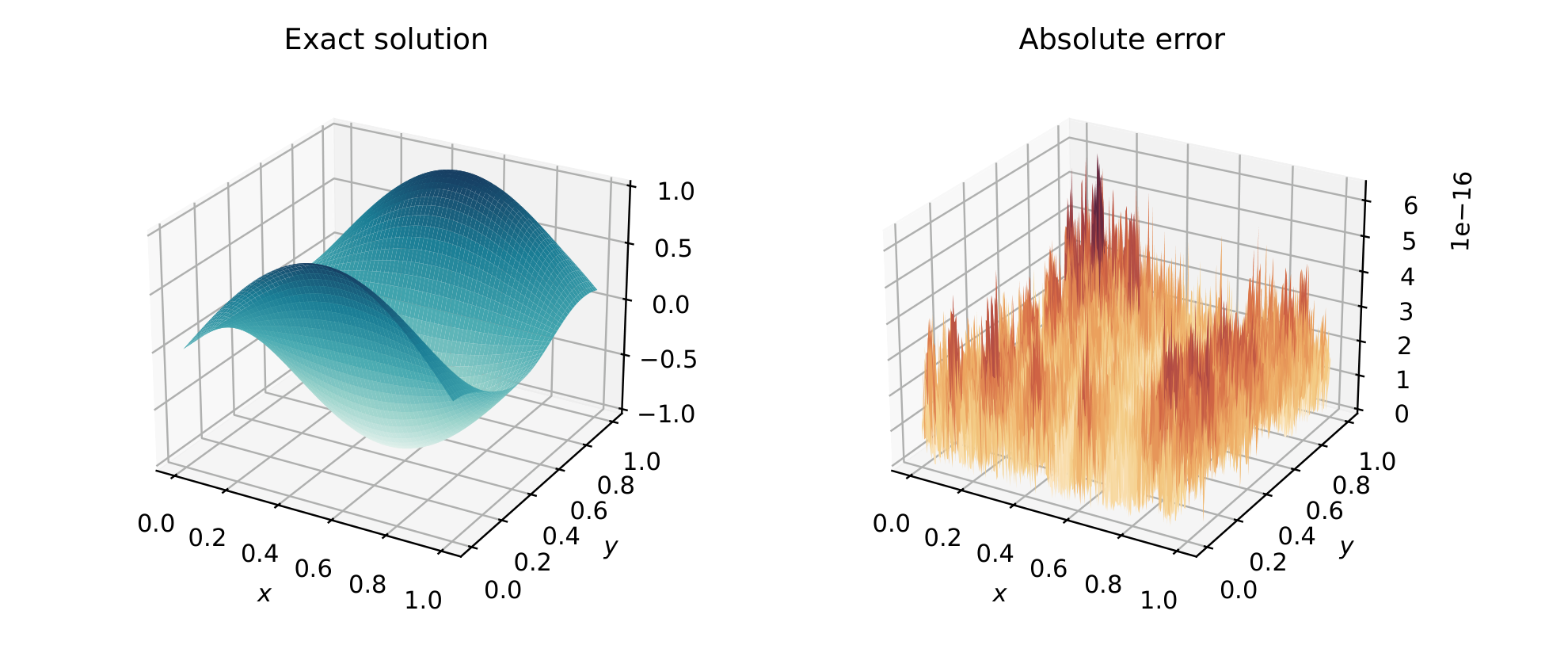}\caption{Exact solution (left) and absolute error (right) for the 2D asymmetric nonlinear flux equation.}\label{fig:field6}\end{figure}

Figure~\ref{fig:field6} shows the distributions of the exact solution and the final absolute error, respectively. The maximum absolute error is $6.4059\times10^{-16}$. This shows that OI-GMRES obtains a highly accurate approximate solution when solving the two-dimensional asymmetric nonlinear flux equation.

\FloatBarrier
\subsection{Two-dimensional steady modified sine--Gordon equation}
Consider the following two-dimensional steady modified sine--Gordon equation:
\begin{equation}\begin{cases}-\Delta u+u^3+\sin u=f,&(x,y)\in(0,1)^2,\\u=0,&(x,y)\in\partial\Omega.\end{cases}\end{equation}
Let $s=\sin(\pi x)\sin(\pi y)$, and take $u_*=s$ and $f=2\pi^2s+s^3+\sin s$.
For related studies of this example, see reference~\cite{case10}.

The sampling counts, network widths, and Adam step counts are the same as in Section~\ref{sec:case1}.

Table~\ref{tab:case7} compares the numerical results of PINN, SNN, and OI-GMRES. The relative $L^2$ error and maximum absolute error of PINN are $3.3843\times10^{-4}$ and $7.0416\times10^{-4}$, respectively. The relative $L^2$ error and maximum absolute error of SNN are $1.3900\times10^{-9}$ and $5.8771\times10^{-9}$, respectively. The relative $L^2$ error and maximum absolute error of OI-GMRES are $4.1354\times10^{-17}$ and $6.2585\times10^{-17}$, respectively. In this example, both errors of OI-GMRES are lower than those of PINN and SNN.

\begin{table}[H]\centering\small\caption{Accuracy of PINN, SNN, and OI-GMRES for the 2D steady modified sine--Gordon equation.}\label{tab:case7}\begin{tabular}{ccc}\toprule Method & $E_2$ & $\Einf$ \\ \midrule
PINN & $3.3843\times10^{-4}$ & $7.0416\times10^{-4}$ \\
SNN & $1.3900\times10^{-9}$ & $5.8771\times10^{-9}$ \\
OI-GMRES (ours) & $4.1354\times10^{-17}$ & $6.2585\times10^{-17}$ \\
\bottomrule\end{tabular}\end{table}

\begin{figure}[H]\centering\includegraphics[width=.90\linewidth]{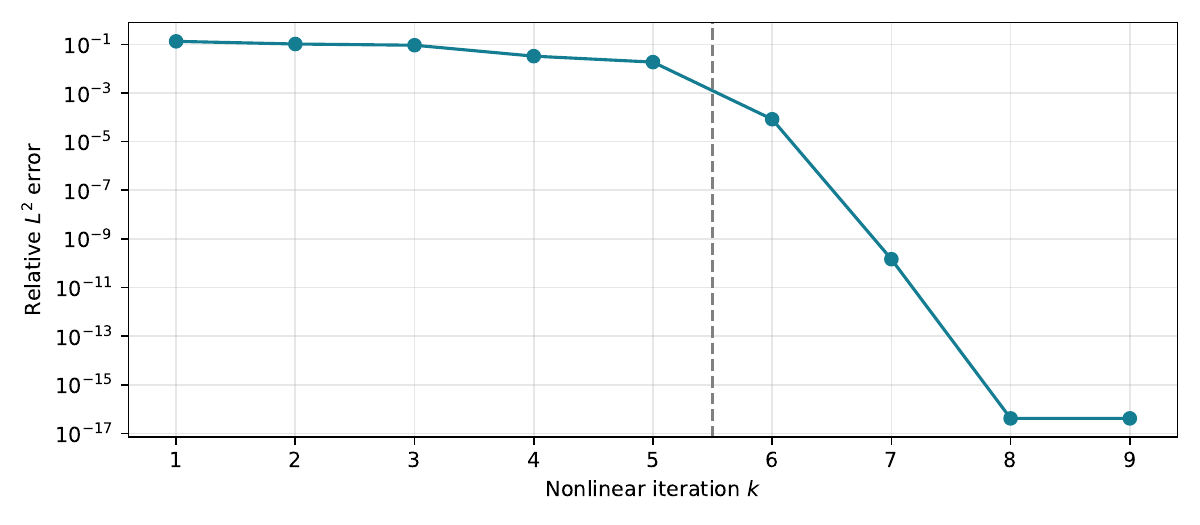}\caption{Relative $L^2$ error after each nonlinear iteration $k$ (left of the dashed line: Picard; right: Newton) for the 2D steady modified sine--Gordon equation.}\label{fig:conv7}\end{figure}

Table~\ref{tab:monitor7} reports the errors at the independent validation points and the equation residuals at the monitoring points, and Figure~\ref{fig:conv7} shows the relative $L^2$ error versus the number of iterations. The relative error decreases from $1.3299\times10^{-1}$ at the first nonlinear iteration to $4.1354\times10^{-17}$ at the ninth nonlinear iteration. The equation residual decreases from $1.443\times10^{-1}$ at the first nonlinear iteration to $5.474\times10^{-16}$ at the ninth nonlinear iteration. The ninth nonlinear iteration satisfies the stopping criterion, so the iteration is terminated.

\begin{table}[H]\centering\small
\caption{Errors and equation residuals after each Picard and Newton iteration for the 2D steady modified sine--Gordon equation.}\label{tab:monitor7}
\setlength{\tabcolsep}{2pt}\begin{tabular}{lcccc}\toprule Stage & Iteration index $k$ & $E_2$ & $\Einf$ & $R$ \\ \midrule
\multirow{5}{*}{Picard iteration} & 1 & $1.3299\times10^{-1}$ & $1.6367\times10^{-1}$ & $1.443\times10^{-1}$ \\
 & 2 & $1.0337\times10^{-1}$ & $1.1015\times10^{-1}$ & $1.001\times10^{-1}$ \\
 & 3 & $9.2159\times10^{-2}$ & $1.0626\times10^{-1}$ & $8.270\times10^{-2}$ \\
 & 4 & $3.2710\times10^{-2}$ & $3.3575\times10^{-2}$ & $3.994\times10^{-2}$ \\
 & 5 & $1.8621\times10^{-2}$ & $2.3127\times10^{-2}$ & $2.462\times10^{-2}$ \\
\midrule
\multirow{3}{*}{Newton iteration} & 6 & $8.3238\times10^{-5}$ & $1.1880\times10^{-4}$ & $2.211\times10^{-4}$ \\
 & 7 & $1.4607\times10^{-10}$ & $1.8964\times10^{-10}$ & $8.645\times10^{-10}$ \\
 & 8, 9 & $4.1354\times10^{-17}$ & $6.2585\times10^{-17}$ & $5.474\times10^{-16}$ \\

\bottomrule\end{tabular}
\end{table}

\begin{figure}[H]\centering\includegraphics[width=.90\linewidth]{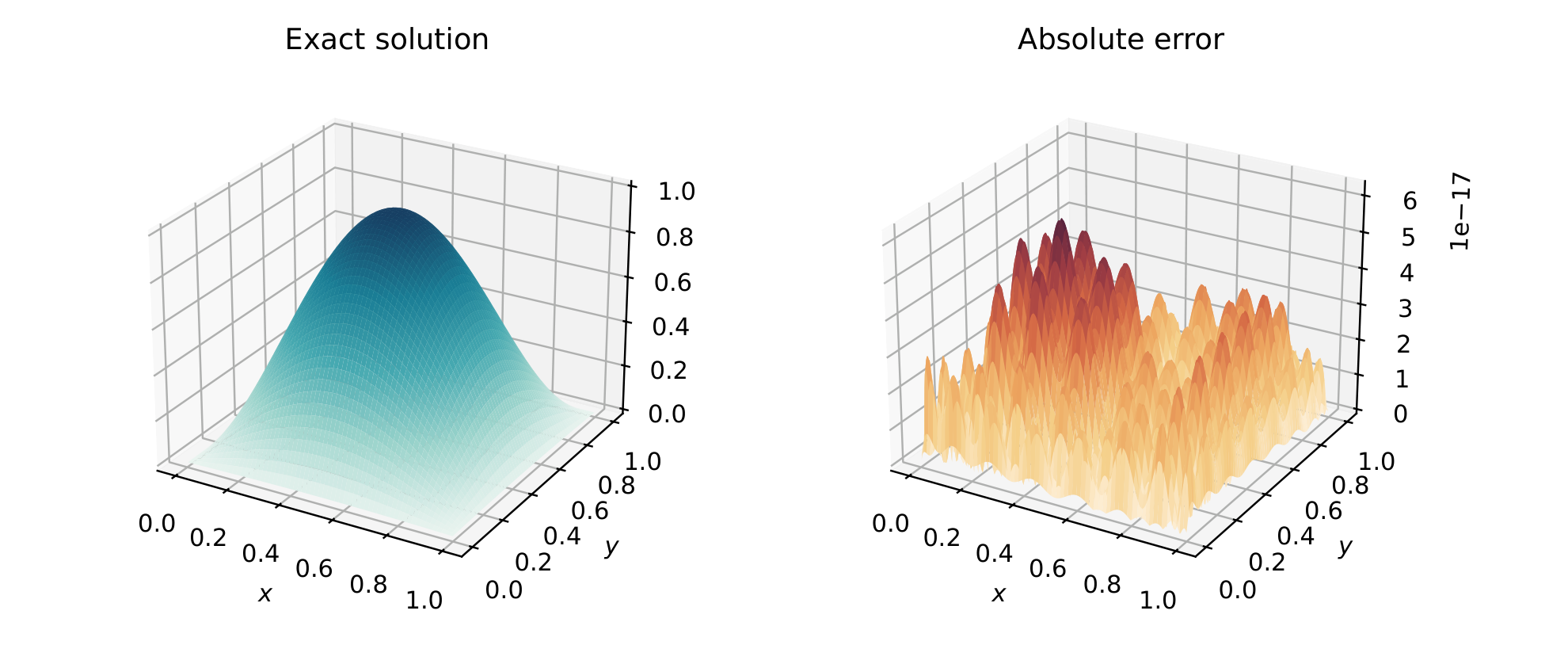}\caption{Exact solution (left) and absolute error (right) for the 2D steady modified sine--Gordon equation.}\label{fig:field7}\end{figure}

Figure~\ref{fig:field7} shows the distributions of the exact solution and the final absolute error, respectively. The maximum absolute error is $6.2585\times10^{-17}$. This shows that OI-GMRES obtains a highly accurate approximate solution when solving the two-dimensional steady modified sine--Gordon equation.

\FloatBarrier
\subsection{Two-dimensional steady incompressible Navier-Stokes equations}\label{sec:case8}
Consider the steady incompressible Navier-Stokes equations on $\Omega=(0,1)^2$:
\begin{equation}
\begin{cases}
u u_x+v u_y+p_x-\nu\Delta u=f_1,\\
u v_x+v v_y+p_y-\nu\Delta v=f_2,\\
u_x+v_y=0,
\end{cases}\qquad (x,y)\in\Omega.
\end{equation}
Here $(u,v)$ is the velocity and $p$ the pressure; $\mathrm{Re}$ and $\nu$ denote the Reynolds number and kinematic viscosity. Take $\mathrm{Re}=100$ and $\nu=1/\mathrm{Re}=10^{-2}$. The manufactured exact solution is
\begin{equation}
u_*=\sin(\pi x)\cos(\pi y),\qquad
v_*=-\cos(\pi x)\sin(\pi y),\qquad
p_*=\cos(\pi x)\cos(\pi y).
\end{equation}
Writing $s_x=\sin(\pi x)$, $c_x=\cos(\pi x)$, $s_y=\sin(\pi y)$, and $c_y=\cos(\pi y)$, the source terms are
\[
f_1=\pi s_xc_x+(2\nu\pi^2-\pi)s_xc_y,\qquad
f_2=\pi s_yc_y-(\pi+2\nu\pi^2)c_xs_y.
\]
The boundary conditions prescribe $(u,v)=(u_*,v_*)$ on $\partial\Omega$. Pressure is fixed only by the point gauge $p(0,0)=1$; no pressure Dirichlet condition is imposed on the other boundary points.
For related studies of this example, see reference~\cite{nsincverify}.

The training, monitoring, and independent validation grids contain $48^2$, $64^2$, and $96^2$ points, respectively. OI-GMRES and independent SNN use 1000 Adam steps per network training, while PINN uses 50000 Adam steps. OI-GMRES doubles its width from 4 to 2048 over at most ten directions; PINN and SNN both use width 128. The network has two independent input variables $(x,y)$.

Table~\ref{tab:case8} compares the numerical results of PINN, SNN, and OI-GMRES. The relative $L^2$ error and maximum absolute error of PINN are $7.4018\times10^{-4}$ and $1.2445\times10^{-3}$, respectively. The relative $L^2$ error and maximum absolute error of SNN are $9.9754\times10^{-10}$ and $2.5649\times10^{-9}$, respectively. The relative $L^2$ error and maximum absolute error of OI-GMRES are $1.0190\times10^{-15}$ and $3.1300\times10^{-15}$, respectively. In this example, both errors of OI-GMRES are lower than those of PINN and SNN.

\begin{figure}[H]\centering\includegraphics[width=.90\linewidth]{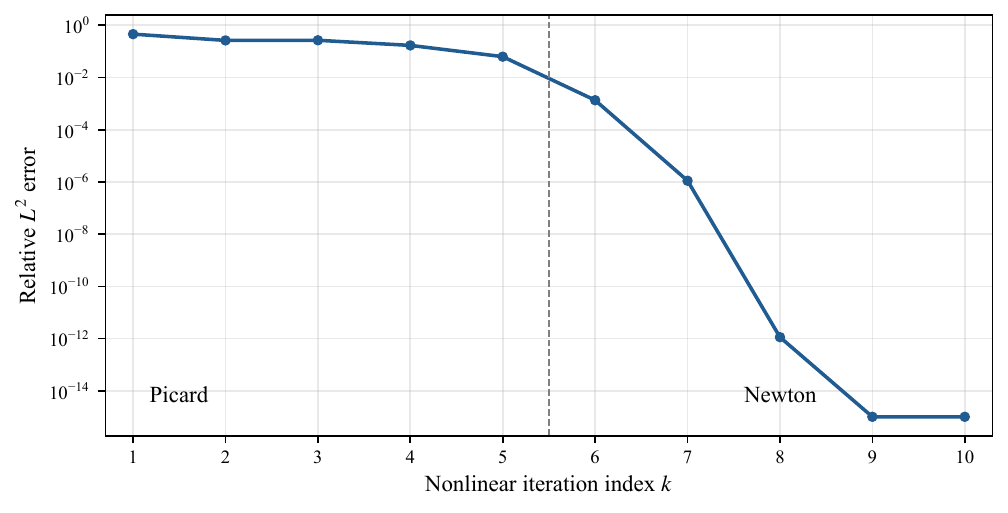}\caption{Relative $L^2$ error versus nonlinear iteration index $k$ (left of the dashed line: Picard; right: Newton) for the two-dimensional steady incompressible Navier-Stokes equations.}\label{fig:conv8}\end{figure}

\begin{table}[H]\centering\small\caption{Accuracy of PINN, SNN, and OI-GMRES for the 2D steady incompressible Navier-Stokes equations.}\label{tab:case8}\begin{tabular}{ccc}\toprule Method & $E_2$ & $\Einf$ \\ \midrule
PINN & $7.4018\times10^{-4}$ & $1.2445\times10^{-3}$ \\
SNN & $9.9754\times10^{-10}$ & $2.5649\times10^{-9}$ \\
OI-GMRES (ours) & $1.0190\times10^{-15}$ & $3.1300\times10^{-15}$ \\
\bottomrule\end{tabular}\end{table}
Table~\ref{tab:monitor8} reports the errors and equation residuals at the monitoring points, and Figure~\ref{fig:conv8} shows the relative $L^2$ error versus the number of iterations. The relative error decreases from $4.5957\times10^{-1}$ at the first nonlinear iteration to $1.0168\times10^{-15}$ at the tenth nonlinear iteration. The equation residual decreases from $1.648\times10^{-2}$ at the first nonlinear iteration to $5.087\times10^{-16}$ at the tenth nonlinear iteration. The tenth nonlinear iteration reaches the maximum number of iterations, so the iteration is terminated.

\begin{table}[H]\centering\small
\caption{Errors and equation residuals versus nonlinear iteration for the two-dimensional steady incompressible Navier-Stokes equations.}\label{tab:monitor8}
\setlength{\tabcolsep}{2pt}\begin{tabular}{lcccc}\toprule Stage & Iteration index $k$ & $E_2$ & $\Einf$ & $R$ \\ \midrule
\multirow{5}{*}{Picard iteration} & 1 & $4.5957\times10^{-1}$ & $4.9132\times10^{-1}$ & $1.648\times10^{-2}$ \\
 & 2 & $2.6436\times10^{-1}$ & $3.4298\times10^{-1}$ & $1.069\times10^{-2}$ \\
 & 3 & $2.6706\times10^{-1}$ & $3.1007\times10^{-1}$ & $6.269\times10^{-3}$ \\
 & 4 & $1.7009\times10^{-1}$ & $2.0575\times10^{-1}$ & $6.051\times10^{-3}$ \\
 & 5 & $6.3095\times10^{-2}$ & $8.5419\times10^{-2}$ & $5.271\times10^{-3}$ \\
\midrule
\multirow{4}{*}{Newton iteration} & 6 & $1.3528\times10^{-3}$ & $2.3277\times10^{-3}$ & $1.246\times10^{-4}$ \\
 & 7 & $1.1179\times10^{-6}$ & $2.5195\times10^{-6}$ & $1.998\times10^{-7}$ \\
 & 8 & $1.1405\times10^{-12}$ & $2.8550\times10^{-12}$ & $3.746\times10^{-13}$ \\
 & 9, 10 & $1.0168\times10^{-15}$ & $3.0143\times10^{-15}$ & $5.087\times10^{-16}$ \\

\bottomrule\end{tabular}\end{table}

\begin{figure}[H]\centering\includegraphics[width=.90\linewidth]{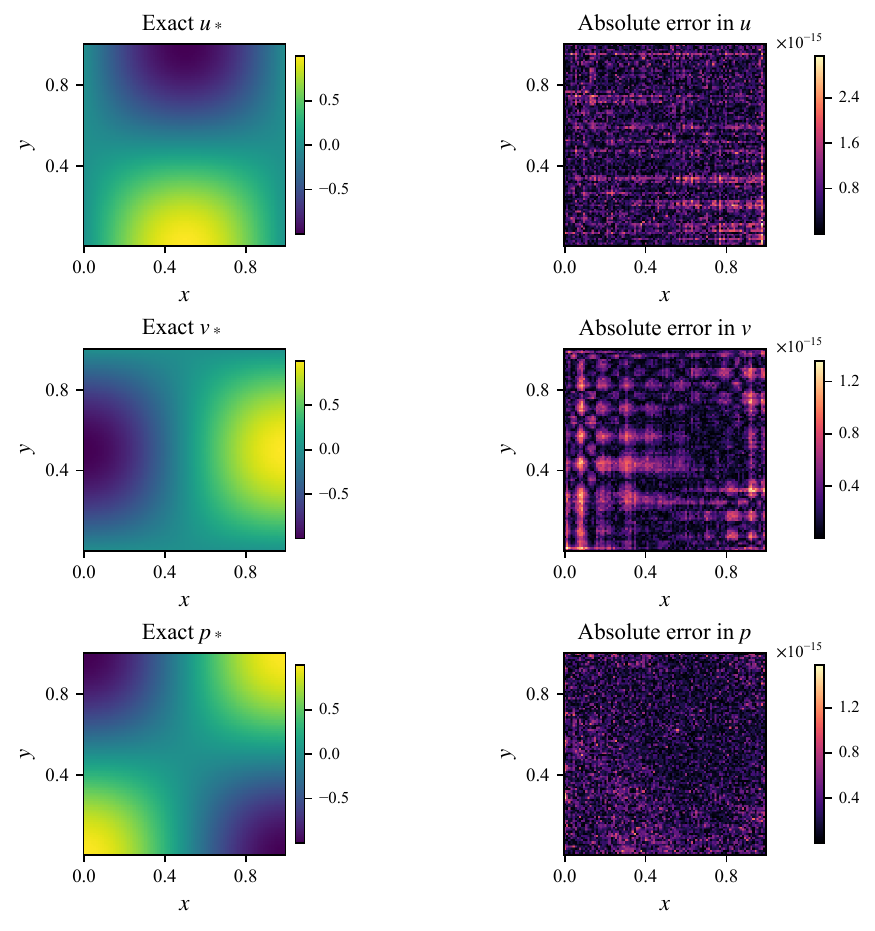}\caption{Exact solution (left) and absolute error (right) for the two-dimensional steady incompressible Navier-Stokes equations.}\label{fig:field8}\end{figure}

Figure~\ref{fig:field8} shows the distributions of the exact solution and the final absolute error, respectively. The maximum absolute error is $3.1300\times10^{-15}$. This shows that OI-GMRES obtains a highly accurate approximate solution when solving the two-dimensional steady incompressible Navier--Stokes equations.

\FloatBarrier
\subsection{Two-dimensional steady compressible Navier-Stokes equations}
Consider a manufactured ideal-gas flow on $\Omega=(0,1)^2$. With $\boldsymbol w=(u,v)^T$, the steady compressible Navier-Stokes equations used in this test are
\begin{equation}\label{eq:compressible-ns}
\begin{cases}
\nabla\!\cdot(\rho\boldsymbol w)=f_\rho,\\
\rho(\boldsymbol w\!\cdot\nabla)\boldsymbol w+\nabla p-\nabla\!\cdot\boldsymbol\tau=\boldsymbol f_m,\\
\rho c_v\boldsymbol w\!\cdot\nabla T+p\nabla\!\cdot\boldsymbol w-\kappa\Delta T-\boldsymbol\tau:\nabla\boldsymbol w=f_T,\\
p=\rho T.
\end{cases}
\end{equation}
Here $\rho$ is density, $T$ temperature, $\boldsymbol\tau$ viscous stress, and $I$ the identity tensor; $:$ denotes double contraction. The coefficients $\mu$, $c_v$, and $\kappa$ are dynamic viscosity, constant-volume specific heat, and thermal conductivity, respectively:
\[
\boldsymbol\tau=\mu\left(\nabla\boldsymbol w+(\nabla\boldsymbol w)^T-\tfrac23(\nabla\!\cdot\boldsymbol w)I\right),
\]
\[
\mu=\frac1{\mathrm{Re}},\quad c_v=\frac1{\gamma-1},\quad
\kappa=\frac{\mu\gamma}{(\gamma-1)\mathrm{Pr}},
\]
Here $\gamma$ is the specific-heat ratio and $\mathrm{Pr}$ the Prandtl number. Take $\mathrm{Re}=100$, $\gamma=1.4$, and $\mathrm{Pr}=0.72$. The exact solution is
\begin{equation}
\begin{aligned}
\rho_*&=1+\tfrac1{10}\cos(\pi x)\cos(\pi y),&
u_*&=\sin(\pi x)\cos(\pi y),\\
v_*&=-\cos(\pi x)\sin(\pi y),&
T_*&=1+\tfrac1{10}\sin(\pi x)\sin(\pi y).
\end{aligned}
\end{equation}
The sources $(f_\rho,\boldsymbol f_m,f_T)$ are obtained by substituting this exact solution into the left-hand sides of~\eqref{eq:compressible-ns}; in particular,
$f_\rho=\frac{\pi}{20}[\cos(2\pi x)-\cos(2\pi y)]$.
The boundary conditions prescribe $(\rho,u,v,T)=(\rho_*,u_*,v_*,T_*)$ on all four edges of $\partial\Omega$.
For related studies of this example, see reference~\cite{nscompverify}.

The sampling counts, network widths, and Adam step counts are the same as in Section~\ref{sec:case8}.

Table~\ref{tab:case9} compares the numerical results of PINN, SNN, and OI-GMRES. The relative $L^2$ error and maximum absolute error of PINN are $4.0594\times10^{-2}$ and $9.4234\times10^{-2}$, respectively. The relative $L^2$ error and maximum absolute error of SNN are $7.6195\times10^{-10}$ and $5.1803\times10^{-9}$, respectively. The relative $L^2$ error and maximum absolute error of OI-GMRES are $1.4020\times10^{-16}$ and $8.2426\times10^{-16}$, respectively. In this example, both errors of OI-GMRES are lower than those of PINN and SNN.

\begin{figure}[H]\centering\includegraphics[width=.90\linewidth]{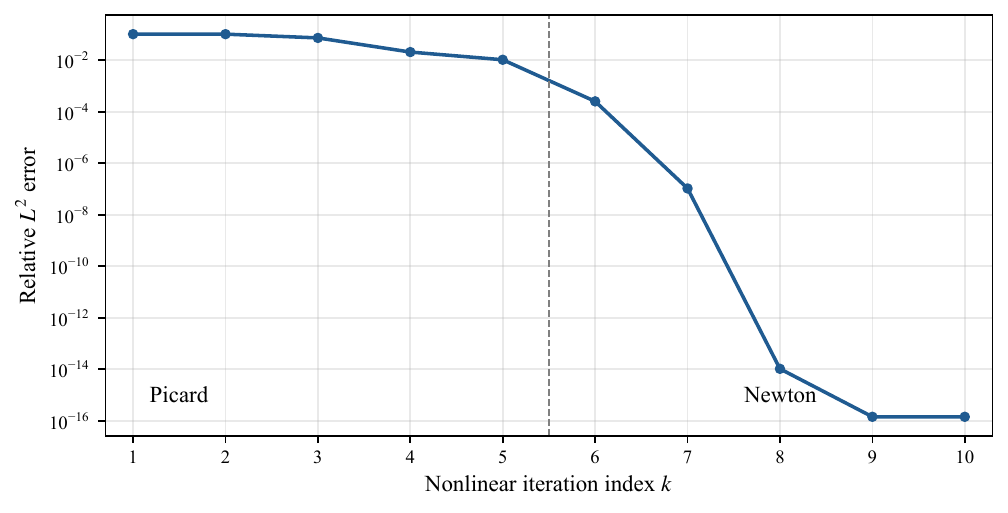}\caption{Relative $L^2$ error versus nonlinear iteration index $k$ (left of the dashed line: Picard; right: Newton) for the two-dimensional steady compressible Navier-Stokes equations.}\label{fig:conv9}\end{figure}

\begin{table}[H]\centering\small\caption{Accuracy of PINN, SNN, and OI-GMRES for the 2D steady compressible Navier-Stokes equations.}\label{tab:case9}\begin{tabular}{ccc}\toprule Method & $E_2$ & $\Einf$ \\ \midrule
PINN & $4.0594\times10^{-2}$ & $9.4234\times10^{-2}$ \\
SNN & $7.6195\times10^{-10}$ & $5.1803\times10^{-9}$ \\
OI-GMRES (ours) & $1.4020\times10^{-16}$ & $8.2426\times10^{-16}$ \\
\bottomrule\end{tabular}\end{table}
Table~\ref{tab:monitor9} reports the errors and equation residuals at the monitoring points, and Figure~\ref{fig:conv9} shows the relative $L^2$ error versus the number of iterations. The relative error decreases from $1.0393\times10^{-1}$ at the first nonlinear iteration to $1.4252\times10^{-16}$ at the tenth nonlinear iteration. The equation residual decreases from $9.911\times10^{-3}$ at the first nonlinear iteration to $1.412\times10^{-16}$ at the tenth nonlinear iteration. The tenth nonlinear iteration satisfies the stopping criterion, so the iteration is terminated.

\begin{table}[H]\centering\small
\caption{Errors and equation residuals versus nonlinear iteration for the two-dimensional steady compressible Navier-Stokes equations.}\label{tab:monitor9}
\setlength{\tabcolsep}{2pt}\begin{tabular}{lcccc}\toprule Stage & Iteration index $k$ & $E_2$ & $\Einf$ & $R$ \\ \midrule
\multirow{5}{*}{Picard iteration} & 1 & $1.0393\times10^{-1}$ & $2.0359\times10^{-1}$ & $9.911\times10^{-3}$ \\
 & 2 & $1.0376\times10^{-1}$ & $2.2021\times10^{-1}$ & $9.407\times10^{-3}$ \\
 & 3 & $7.4118\times10^{-2}$ & $2.4944\times10^{-1}$ & $8.631\times10^{-3}$ \\
 & 4 & $2.0923\times10^{-2}$ & $5.6554\times10^{-2}$ & $6.293\times10^{-3}$ \\
 & 5 & $1.0506\times10^{-2}$ & $2.9289\times10^{-2}$ & $2.666\times10^{-3}$ \\
\midrule
\multirow{4}{*}{Newton iteration} & 6 & $2.5416\times10^{-4}$ & $8.4978\times10^{-4}$ & $5.503\times10^{-5}$ \\
 & 7 & $1.0551\times10^{-7}$ & $4.6848\times10^{-7}$ & $4.676\times10^{-8}$ \\
 & 8 & $1.0404\times10^{-14}$ & $5.1655\times10^{-14}$ & $7.238\times10^{-15}$ \\
 & 9, 10 & $1.4252\times10^{-16}$ & $9.2034\times10^{-16}$ & $1.412\times10^{-16}$ \\

\bottomrule\end{tabular}\end{table}

\begin{figure}[H]\centering\includegraphics[width=.80\linewidth]{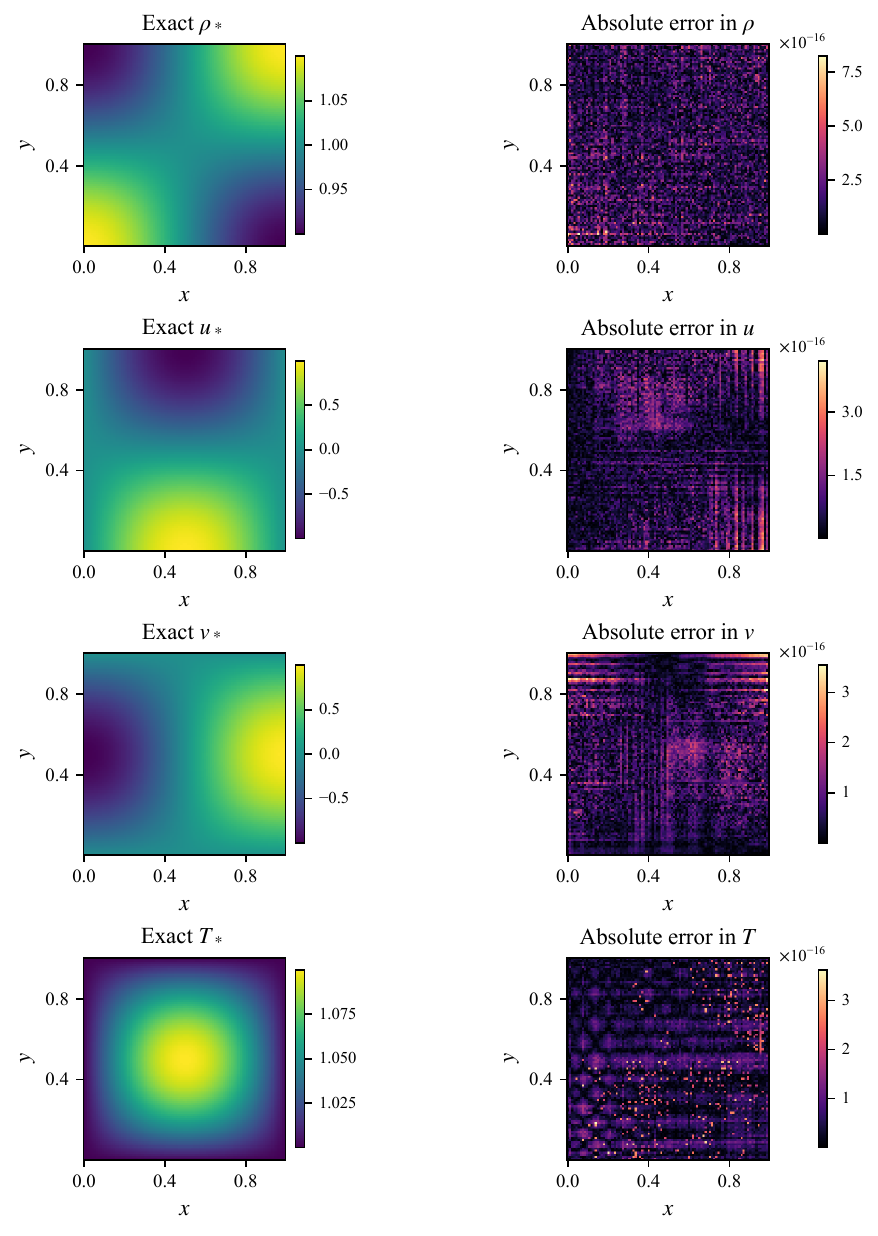}\caption{Exact solution (left) and absolute error (right) for the two-dimensional steady compressible Navier-Stokes equations.}\label{fig:field9}\end{figure}

Figure~\ref{fig:field9} shows the distributions of the exact solution and the final absolute error, respectively. The maximum absolute error is $8.2426\times10^{-16}$. This shows that OI-GMRES obtains a highly accurate approximate solution when solving the two-dimensional steady compressible Navier--Stokes equations.

\FloatBarrier
\subsection{Two-dimensional steady Euler equations: rectangular Ringleb flow}
Consider the smooth Ringleb flow benchmark on the rectangle
$\Omega=(-1.15,-0.75)\times(0.15,0.55)$, with the analytical solution defined below. With $\boldsymbol w=(u,v)^T$, the source-free steady Euler equations are
\begin{equation}
\begin{cases}
\nabla\!\cdot(\rho\boldsymbol w)=0,\\
\rho(\boldsymbol w\!\cdot\nabla)\boldsymbol w+\nabla p=\boldsymbol 0,\\
\rho c_v\boldsymbol w\!\cdot\nabla T+p\nabla\!\cdot\boldsymbol w=0,\\
p=\rho T,\qquad c_v=1/(\gamma-1),\qquad\gamma=1.4.
\end{cases}
\end{equation}
The analytical solution is specified implicitly by the hodograph relations, where $c=c(x,y)$ denotes the dimensionless speed of sound. Define
\begin{equation}\label{eq:ringleb-implicit}
\begin{aligned}
J(c)&=\frac1c+\frac1{3c^3}+\frac1{5c^5}-\frac12\log\frac{1+c}{1-c},\\
A(c)&=\frac1{10c^5(1-c^2)},\\
\left(x-\frac{J(c)}2\right)^2+y^2&=A(c)^2.
\end{aligned}
\end{equation}
For each $(x,y)\in\Omega$, the value of $c(x,y)$ is determined from the last relation in~\eqref{eq:ringleb-implicit} by selecting the root in $0.85<c<0.999$. This interval specifies the range of $c$ used for root selection. The exact solution is then given by
\begin{equation}
\begin{aligned}
V&=\sqrt{5(1-c^2)},&K&=\frac{x-J(c)/2}{A(c)},\\
\rho_*&=c^5,&T_*&=\frac57c^2,\\
u_*&=V\sqrt{\frac{1+K}{2}},&v_*&=V\sqrt{\frac{1-K}{2}}.
\end{aligned}
\end{equation}
Here $V$ is the flow speed and $K=(u_*^2-v_*^2)/V^2$ is a dimensionless directional parameter. The positive square-root branch is used on this rectangle. Analytical traces of $(\rho_*,u_*,v_*,T_*)$ are prescribed on all four edges.
For related studies of this example, see reference~\cite{ringleb}.

The sampling counts, network widths, and Adam step counts are the same as in Section~\ref{sec:case8}.

Table~\ref{tab:case10} compares the numerical results of PINN, SNN, and OI-GMRES. The relative $L^2$ error and maximum absolute error of PINN are $1.6352\times10^{-4}$ and $5.5418\times10^{-4}$, respectively. The relative $L^2$ error and maximum absolute error of SNN are $2.1716\times10^{-9}$ and $1.4626\times10^{-8}$, respectively. The relative $L^2$ error and maximum absolute error of OI-GMRES are $1.8612\times10^{-15}$ and $1.0457\times10^{-14}$, respectively. In this example, both errors of OI-GMRES are lower than those of PINN and SNN.

\begin{figure}[H]\centering\includegraphics[width=.90\linewidth]{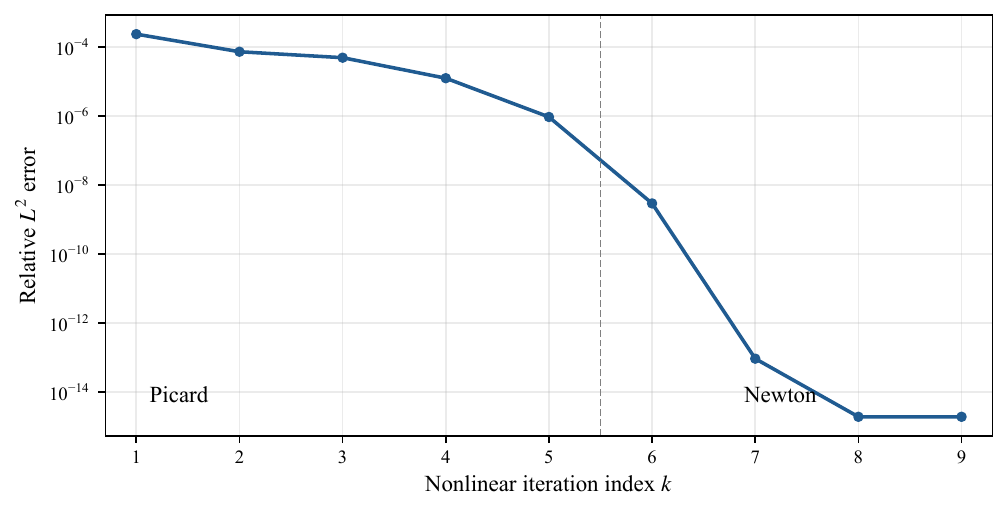}\caption{Relative $L^2$ error versus nonlinear iteration index $k$ (left of the dashed line: Picard; right: Newton) for the two-dimensional steady Euler equations.}\label{fig:conv10}\end{figure}

\begin{table}[H]\centering\small\caption{Accuracy of PINN, SNN, and OI-GMRES for the rectangular Ringleb Euler problem.}\label{tab:case10}\begin{tabular}{ccc}\toprule Method & $E_2$ & $\Einf$ \\ \midrule
PINN & $1.6352\times10^{-4}$ & $5.5418\times10^{-4}$ \\
SNN & $2.1716\times10^{-9}$ & $1.4626\times10^{-8}$ \\
OI-GMRES (ours) & $1.8612\times10^{-15}$ & $1.0457\times10^{-14}$ \\
\bottomrule\end{tabular}\end{table}
Table~\ref{tab:monitor10} reports the errors and equation residuals at the monitoring points, and Figure~\ref{fig:conv10} shows the relative $L^2$ error versus the number of iterations. The relative error decreases from $2.3180\times10^{-4}$ at the first nonlinear iteration to $1.8991\times10^{-15}$ at the ninth nonlinear iteration. The equation residual decreases from $1.442\times10^{-5}$ at the first nonlinear iteration to $1.288\times10^{-16}$ at the ninth nonlinear iteration. The ninth nonlinear iteration satisfies the stopping criterion, so the iteration is terminated.

\begin{table}[H]\centering\small
\caption{Errors and equation residuals versus nonlinear iteration for the two-dimensional steady Euler equations.}\label{tab:monitor10}
\setlength{\tabcolsep}{2pt}\begin{tabular}{lcccc}\toprule Stage & Iteration index $k$ & $E_2$ & $\Einf$ & $R$ \\ \midrule
\multirow{5}{*}{Picard iteration} & 1 & $2.3180\times10^{-4}$ & $3.9879\times10^{-4}$ & $1.442\times10^{-5}$ \\
 & 2 & $7.1643\times10^{-5}$ & $1.1992\times10^{-4}$ & $5.579\times10^{-6}$ \\
 & 3 & $4.8173\times10^{-5}$ & $9.8444\times10^{-5}$ & $3.797\times10^{-6}$ \\
 & 4 & $1.2258\times10^{-5}$ & $2.5545\times10^{-5}$ & $2.106\times10^{-6}$ \\
 & 5 & $9.2334\times10^{-7}$ & $2.1648\times10^{-6}$ & $1.474\times10^{-7}$ \\
\midrule
\multirow{3}{*}{Newton iteration} & 6 & $2.8890\times10^{-9}$ & $7.6197\times10^{-9}$ & $9.656\times10^{-10}$ \\
 & 7 & $9.1779\times10^{-14}$ & $3.4483\times10^{-13}$ & $3.821\times10^{-14}$ \\
 & 8, 9 & $1.8991\times10^{-15}$ & $1.2037\times10^{-14}$ & $1.288\times10^{-16}$ \\

\bottomrule\end{tabular}\end{table}

\begin{figure}[H]\centering\includegraphics[width=.90\linewidth]{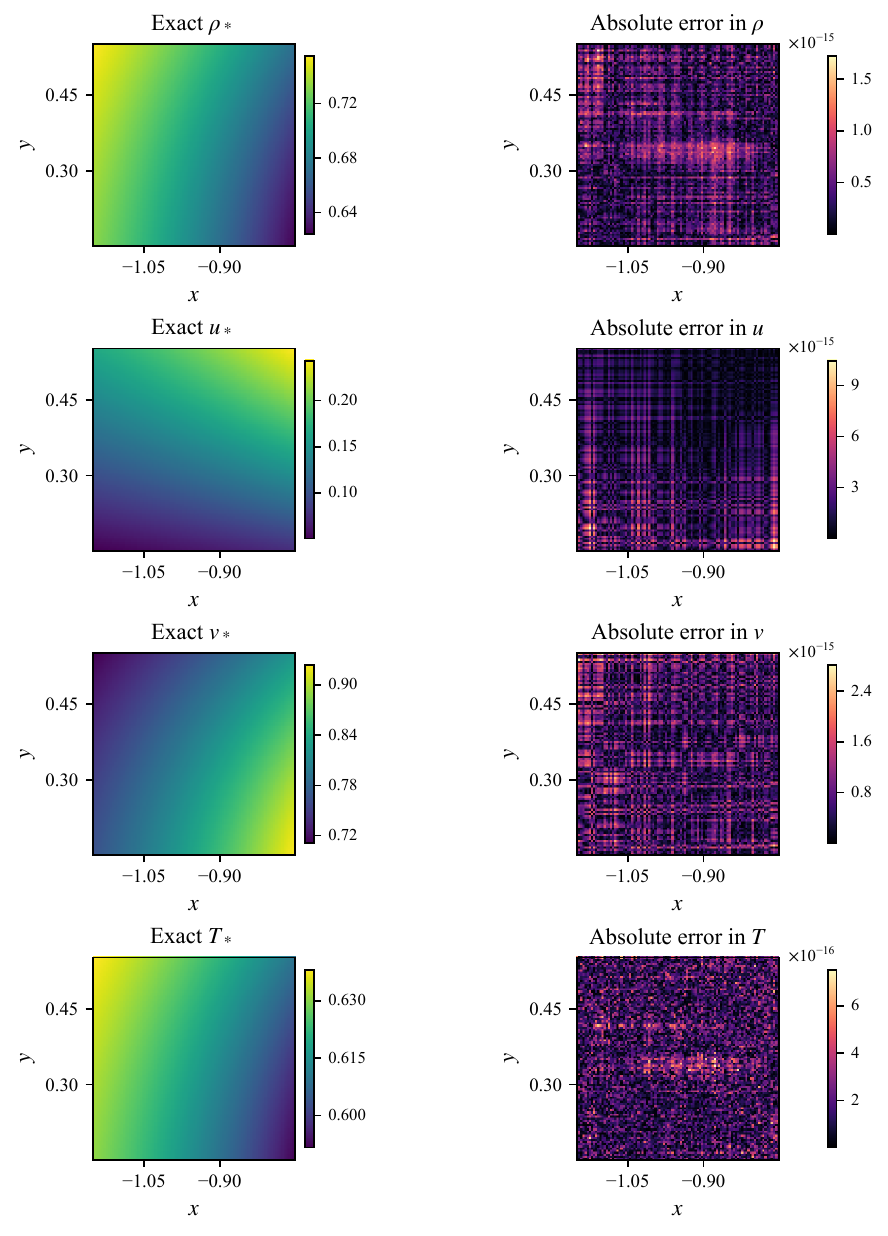}\caption{Exact solution (left) and absolute error (right) for the two-dimensional steady Euler equations.}\label{fig:field10}\end{figure}

Figure~\ref{fig:field10} shows the distributions of the exact solution and the final absolute error, respectively. The maximum absolute error is $1.0457\times10^{-14}$. This shows that OI-GMRES obtains a highly accurate approximate solution when solving the two-dimensional steady Euler equations.

\FloatBarrier
\section{Conclusion}\label{sec:conclusion}

We have proposed OI-GMRES, an operator iteration method that combines neural networks with GMRES for solving partial differential equations with nonsymmetric operators. At each step, we solve an auxiliary equation using a neural network method and apply boundary correction to obtain a basis function satisfying the homogeneous boundary conditions. We then recompute all the combination coefficients to minimize the equation residual norm in the expanded approximation subspace. For nonlinear problems, we use OI-GMRES to solve the linear correction equations arising from Picard and Newton linearizations.

We have derived error estimates for boundary correction and established the relation between the basis functions and the set of orthogonal functions generated by modified Gram--Schmidt orthogonalization. We convert residual minimization for the partial differential equation into residual minimization for a small-scale algebraic system and prove that the residual of the partial differential equation does not increase as the number of iterations increases.

In all four linear and six nonlinear examples, OI-GMRES yields smaller relative $L^2$ errors and maximum absolute errors than PINN and SNN at the independent validation points. For the three two-dimensional steady flows, the relative $L^2$ errors are $1.0190\times10^{-15}$ for the incompressible Navier--Stokes equations, $1.4020\times10^{-16}$ for the compressible Navier--Stokes equations, and $1.8612\times10^{-15}$ for the Euler equations (Ringleb flow). These results show that OI-GMRES can attain solution accuracy at the level of machine precision even for coupled nonlinear systems.

\section*{Funding}
This work is partially supported by the Science Challenge Project (No. TZ2026004) and the National Natural Science Foundation of China (No. 12671522).

\section*{CRediT authorship contribution statement}
\textbf{Yi Sun:} Methodology, Software, Writing -- original draft. \textbf{Zhaodong Xu:} Methodology. \textbf{Zhiqiang Sheng:} Conceptualization, Methodology, Supervision, Funding acquisition, Writing -- review \& editing.

\section*{Declaration of competing interest}
The authors declare no competing interests.

\section*{Declaration of generative AI and AI-assisted technologies in the writing process}
The authors used DeepSeek to improve the English language and readability of the manuscript. All AI-assisted revisions were reviewed and edited by the authors, who take full responsibility for the final manuscript.

\section*{Data availability}
The data supporting the findings of this study are available from the corresponding author upon reasonable request.

\section*{Acknowledgments}
The authors thank Bai Long of the Institute of Applied Physics and Computational Mathematics and Dr. Pengyuan Liu of Taiyuan University of Technology for helpful discussions.


\begin{thebibliography}{99}
\small\setlength{\itemsep}{2pt}\normalfont

\bibitem{galerkinneural} M. Ainsworth and J. Dong. Galerkin neural networks: A framework for approximating variational equations with error control. \textit{SIAM Journal on Scientific Computing}, 43 (2021), A2474--A2501. \url{https://doi.org/10.1137/20M1366587}.

\bibitem{multilevel} Z. Aldirany, R. Cottereau, M. Laforest and S. Prudhomme. Multi-level neural networks for accurate solutions of boundary-value problems. \textit{Computer Methods in Applied Mechanics and Engineering}, 419 (2024), 116666. \url{https://doi.org/10.1016/j.cma.2023.116666}.

\bibitem{case5} L. Beir\~ao da Veiga, C. Lovadina and M. Trezzi. CIP-stabilized virtual elements for diffusion-convection-reaction problems. \textit{IMA Journal of Numerical Analysis}, 45 (2025), 934--970. \url{https://doi.org/10.1093/imanum/drae020}.

\bibitem{case10} M. Brunner, D. Praetorius and J. Streitberger. Cost-optimal adaptive FEM with linearization and algebraic solver for semilinear elliptic PDEs. \textit{Numerische Mathematik}, 157 (2025), 409--445. \url{https://doi.org/10.1007/s00211-025-01455-w}.

\bibitem{elm} S. Dong and Z. Li. Local extreme learning machines and domain decomposition for solving linear and nonlinear partial differential equations. \textit{Computer Methods in Applied Mechanics and Engineering}, 387 (2021), 114129. \url{https://doi.org/10.1016/j.cma.2021.114129}.

\bibitem{pielm} V. Dwivedi and B. Srinivasan. Physics informed extreme learning machine (PIELM): A rapid method for the numerical solution of partial differential equations. \textit{Neurocomputing}, 391 (2020), 96--118. \url{https://doi.org/10.1016/j.neucom.2019.12.099}.

\bibitem{nsincverify} P. E. Farrell, M. D. Piggott, G. J. Gorman, D. A. Ham, C. R. Wilson and T. M. Bond. Automated continuous verification for numerical simulation. \textit{Geoscientific Model Development}, 4 (2011), 435--449. \url{https://doi.org/10.5194/gmd-4-435-2011}.

\bibitem{case9} Q. Feng and C. Trenchea. Fourth-order compact finite difference methods for nonlinear convection-diffusion equations. \textit{Journal of Computational Physics}, 555 (2026), 114783. \url{https://doi.org/10.1016/j.jcp.2026.114783}.

\bibitem{ddsnn} Z. Fu, H. Liu, Z. Sheng and B. Xing. Domain decomposition subspace neural network method for solving linear and nonlinear partial differential equations. \textit{Communications in Nonlinear Science and Numerical Simulation}, 158 (2026), 109875. \url{https://doi.org/10.1016/j.cnsns.2026.109875}.

\bibitem{case4} V. Gyrya and K. Lipnikov. The arbitrary order mimetic finite difference method for a diffusion equation with a non-symmetric diffusion tensor. \textit{Journal of Computational Physics}, 348 (2017), 549--566. \url{https://doi.org/10.1016/j.jcp.2017.07.019}.

\bibitem{nsfnets} X. Jin, S. Cai, H. Li and G. E. Karniadakis. NSFnets (Navier--Stokes flow nets): Physics-informed neural networks for the incompressible Navier--Stokes equations. \textit{Journal of Computational Physics}, 426 (2021), 109951. \url{https://doi.org/10.1016/j.jcp.2020.109951}.

\bibitem{case7} T. Lazovskaya, D. Tarkhov, I. Velikorechanin and G. Malykhina. From numerical schemes to neural network architectures: A physics-informed framework for differential equations. \textit{Machine Learning and Knowledge Extraction}, 8 (2026), 329. \url{https://doi.org/10.3390/make8100329}.

\bibitem{case8} C. Liao. Solving partial differential equations with random feature models. \textit{Communications in Nonlinear Science and Numerical Simulation}, 152 (2026), 109343. \url{https://doi.org/10.1016/j.cnsns.2025.109343}.

\bibitem{snnweak} P. Liu, Z. Xu and Z. Sheng. Subspace method based on neural networks for solving the partial differential equation in weak form. \textit{Communications in Nonlinear Science and Numerical Simulation}, 152 (2026), 109367. \url{https://doi.org/10.1016/j.cnsns.2025.109367}.

\bibitem{pinnerror} S. Mishra and R. Molinaro. Estimates on the generalization error of physics-informed neural networks for approximating PDEs. \textit{IMA Journal of Numerical Analysis}, 43 (2023), 1--43. \url{https://doi.org/10.1093/imanum/drab093}.

\bibitem{ringleb} X. Nogueira, L. Cueto-Felgueroso, I. Colominas, H. G\'omez, F. Navarrina and M. Casteleiro. On the accuracy of finite volume and discontinuous Galerkin discretizations for compressible flow on unstructured grids. \textit{International Journal for Numerical Methods in Engineering}, 78 (2009), 1553--1584. \url{https://doi.org/10.1002/nme.2538}.

\bibitem{pinn} M. Raissi, P. Perdikaris and G. E. Karniadakis. Physics-informed neural networks: A deep learning framework for solving forward and inverse problems involving nonlinear partial differential equations. \textit{Journal of Computational Physics}, 378 (2019), 686--707. \url{https://doi.org/10.1016/j.jcp.2018.10.045}.

\bibitem{hiddenfluid} M. Raissi, A. Yazdani and G. E. Karniadakis. Hidden fluid mechanics: Learning velocity and pressure fields from flow visualizations. \textit{Science}, 367 (2020), 1026--1030. \url{https://doi.org/10.1126/science.aaw4741}.

\bibitem{pinnloss} P. Rathore, W. Lei, Z. Frangella, L. Lu and M. Udell. Challenges in training PINNs: A loss landscape perspective. \textit{Proceedings of Machine Learning Research}, 235 (2024), 42159--42191. \url{https://proceedings.mlr.press/v235/rathore24a.html}.

\bibitem{nscompverify} C. J. Roy, C. C. Nelson, T. M. Smith and C. C. Ober. Verification of Euler/Navier--Stokes codes using the method of manufactured solutions. \textit{International Journal for Numerical Methods in Fluids}, 44 (2004), 599--620. \url{https://doi.org/10.1002/fld.660}.

\bibitem{flexible} Y. Saad. A flexible inner--outer preconditioned GMRES algorithm. \textit{SIAM Journal on Scientific Computing}, 14 (1993), 461--469. \url{https://doi.org/10.1137/0914028}.

\bibitem{saadbook} Y. Saad. \textit{Iterative Methods for Sparse Linear Systems}, 2nd ed. Society for Industrial and Applied Mathematics, 2003. \url{https://doi.org/10.1137/1.9780898718003}.

\bibitem{gmres} Y. Saad and M. H. Schultz. GMRES: A generalized minimal residual algorithm for solving nonsymmetric linear systems. \textit{SIAM Journal on Scientific and Statistical Computing}, 7 (1986), 856--869. \url{https://doi.org/10.1137/0907058}.

\bibitem{case6} Y. Shin, J. Darbon and G. E. Karniadakis. On the convergence of physics informed neural networks for linear second-order elliptic and parabolic type PDEs. \textit{Communications in Computational Physics}, 28 (2020), 2042--2074. \url{https://doi.org/10.4208/cicp.OA-2020-0193}.

\bibitem{songfenn} J. Song, W. Cao and W. Zhang. Solving compressible Navier--Stokes equations using the feature-enhanced neural network. \textit{Theoretical and Applied Mechanics Letters}, 16 (2026), 100679. \url{https://doi.org/10.1016/j.taml.2026.100679}.

\bibitem{equilibration} A. van der Sluis. Condition numbers and equilibration of matrices. \textit{Numerische Mathematik}, 14 (1969), 14--23. \url{https://doi.org/10.1007/BF02165096}.

\bibitem{gradientpath} S. Wang, Y. Teng and P. Perdikaris. Understanding and mitigating gradient flow pathologies in physics-informed neural networks. \textit{SIAM Journal on Scientific Computing}, 43 (2021), A3055--A3081. \url{https://doi.org/10.1137/20M1318043}.

\bibitem{multistage} Y. Wang and C.-Y. Lai. Multi-stage neural networks: Function approximator of machine precision. \textit{Journal of Computational Physics}, 504 (2024), 112865. \url{https://doi.org/10.1016/j.jcp.2024.112865}.

\bibitem{eulerpinn} S. Wassing, S. Langer and P. Bekemeyer. Physics-informed neural networks for parametric compressible Euler equations. \textit{Computers \& Fluids}, 270 (2024), 106164. \url{https://doi.org/10.1016/j.compfluid.2023.106164}.

\bibitem{masnn} P. Wu and Z. Sheng. Multi-scale adaptive subspace neural networks for solving partial differential equations with high accuracy. \textit{Communications in Computational Physics}, 40 (2026), 1139--1173. \url{https://doi.org/10.4208/cicp.OA-2025-0202}.

\bibitem{oisd} Z. Xu, B. Long, X. Dai and Z. Sheng. An operator iteration method based on neural networks for solving elliptic problems to machine precision. \textit{arXiv:2612.30840} [math.NA] (2026). \url{https://arxiv.org/abs/2612.30840}.

\bibitem{snn} Z. Xu and Z. Sheng. Subspace method based on neural networks for solving the partial differential equation. \textit{Computers \& Mathematics with Applications}, 195 (2025), 109--138. \url{https://doi.org/10.1016/j.camwa.2025.07.001}.

\bibitem{hints2024} E. Zhang, A. Kahana, A. Kopani\v{c}\'akov\'a, E. Turkel, R. Ranade, J. Pathak and G. E. Karniadakis. Blending neural operators and relaxation methods in PDE numerical solvers. \textit{Nature Machine Intelligence}, 6 (2024), 1303--1313. \url{https://doi.org/10.1038/s42256-024-00910-x}.

\end{thebibliography}
\end{document}